\documentclass[12pt,hidelinks]{amsart}
\usepackage[margin=1in]{geometry}
\numberwithin{equation}{section}

\usepackage{lipsum}
\usepackage{amsfonts}
\usepackage{graphicx}
\usepackage{epstopdf}
\usepackage{algorithmic}
\ifpdf
  \DeclareGraphicsExtensions{.eps,.pdf,.png,.jpg}
\else
  \DeclareGraphicsExtensions{.eps}
\fi

\usepackage{graphicx}
\usepackage{caption}
\usepackage{subcaption}
\usepackage{amsmath,amsfonts,mathrsfs,amssymb,float,color}
\usepackage{enumerate,enumitem}
\usepackage{textcomp}
\usepackage{verbatim}
\usepackage{ upgreek }
\usepackage[T1]{fontenc}
\usepackage[utf8]{inputenc}
\usepackage{hyperref}
\usepackage{epsfig,fancybox,balance}
\usepackage{diagbox}
\usepackage{youngtab}
\usepackage{ dsfont }
\usepackage{enumitem}
\newcommand*{\rom}[1]{\expandafter\@slowromancap\romannumeral #1@}
\usepackage{booktabs}
\newcommand{\beq}[1]{\begin{equation} \label{#1}}
\newcommand{\eeq}{\end{equation}}
\newcommand{\bea}{\bed\begin{array}{rl}}
\newcommand{\eea}{\end{array}\eed}
\newcommand{\bed}{\begin{displaymath}}
\newcommand{\eed}{\end{displaymath}}
\newcommand{\barray}{\begin{array}{ll}}
\newcommand{\earray}{\end{array}}
\newcommand{\disp}{\displaystyle}
\newcommand{\ad}{&\!\disp}
\newcommand{\aad}{&\disp}
\newcommand{\beqa}[1]{\begin{equation}\label{#1}\barray}
\newcommand{\eeqa}{\earray\end{equation}}
\newcommand{\al}{\alpha}
\newcommand{\e}{\varepsilon}

\newcommand{\la}{\lambda}

\newcommand{\sg}{\sigma}

\newcommand{\ga}{\gamma}

\newcommand{\dl}{\delta}
\newcommand{\Dl}{\Delta}
\newcommand{\cd}{(\cdot)}

\newcommand{\sqe}{\sqrt{\e}}
\newcommand{\sqm}{\sqrt{m}}

\def\phi{\varphi}

\def\half{\frac{1}{2}}

\newcommand{\CF}{{\mathcal F}}

\newcommand{\CO}{\mathcal{O}}

\newcommand{\CL}{\mathcal{L}}
\newcommand{\CP}{\mathcal{P}}
\newcommand{\CE}{\mathcal{E}}

\newcommand{\CS}{\mathcal{S}}

\newcommand{\EE}{{\mathbb E}}

\newcommand{\NN}{{\mathbb N}}
\newcommand{\rr}{{\mathbb R}}

\newcommand{\TT}{{\mathbb T}}

\newcommand{\lbar}{\overline}
\newcommand{\wdt}{\widetilde}
\newcommand{\wdh}{\widehat}

\newcommand{\qv}[1]{\langle #1 \rangle}

\usepackage{cleveref}

\theoremstyle{plain}
\newtheorem{theorem}{Theorem}[section]
\theoremstyle{remark}\newtheorem{rem}[theorem]{Remark}\theoremstyle{plain}
\theoremstyle{remark}\theoremstyle{plain}
\crefname{hypothesis}{Hypothesis}{Hypotheses}

\newtheorem{lem}[theorem]{Lemma}
\newtheorem{prop}[theorem]{Proposition}
\newtheorem{cor}[theorem]{Corollary}
\newtheorem{ass}[theorem]{Assumptions}

\theoremstyle{remark}\theoremstyle{plain}
\crefname{fact}{Fact}{Facts}

\newcommand{\thmref}[1]{Theorem~{\rm \ref{#1}}}
\newcommand{\lemref}[1]{Lemma~{\rm \ref{#1}}}

\newcommand{\propref}[1]{Proposition~{\rm \ref{#1}}}

\newcommand{\remref}[1]{Remark~{\rm \ref{#1}}}

\newcommand{\assmref}[1]{Assumption~{\rm \ref{#1}}}
\newcommand{\secref}[1]{Section~{\rm \ref{#1}}}

\definecolor{gray}{rgb}{0.75, 0.75, 0.75}

\newcommand{\BDG}{Burkh\"{o}lder-Davis-Gundy }

\DeclareMathOperator*{\Tr}{Tr}
\newcommand{\ito}{It\^{o} }

\newcommand{\holder}{H\"{o}lder }

\newcommand{\gronwall}{Gr\"{o}nwall }

\begin{document}

\title[Smoluchowski-Kramers meets Khasminskii]{Smoluchowski-Kramers Approximation Meets Khasminskii Averaging Principles in Nonequilibrium Random Environments II}

\author[H. Qian]{Hongjiang Qian}
\address{Department of Mathematics, Wayne State University, Detroit, MI, 48084 USA}
\email{hjqian@wayne.edu}

\author[G. Yin]{George Yin}
\address{Department of Mathematics, University of Connecticut, Storrs, CT, 06269 USA}
\email{gyin@uconn.edu}

\thanks{Corresponding author: Hongjiang Qian. This work was supported in part by the National Science Foundation under grant DMS-2204240.}



\begin{abstract}
This work studies
the simultaneous Smoluchowski-Kramers approximation in conjunction with
Khasminskii's averaging principle for Langevin dynamics in nonequilibrium random environments characterized by fast-varying first-order stochastic differential equations, which yields a fully coupled fast-slow stochastic system. Utilizing the Poisson equation associated with an Ornstein-Uhlenbeck process, it is proven that the
slow component converges weakly
by analyzing the associated martingale problem.
\end{abstract}

\maketitle

\section{Introduction}
The Smoluchowski-Kramers approximation substantially reduces the computational complexity 
by replacing a complex second-order Langevin equation with a much simpler first-order stochastic differential equation in the limit of small mass. Nowadays, this method is highly appreciated and used in complexity reduction for high-friction Newton equations with much simpler equations to calculate chemical reaction rates, particle diffusion,  modeling stochasticity, and a wide range of applications; see the seminal works of Smoluchowski \cite{Smo16}, Kramers \cite{Kra40},  also \cite{Fre04, CF05, FH11, HMVW15, HHV16, XY22, HLL26} and references therein.
In contrast to the developments to date, this work revisits the aforementioned approximation in conjunction with Khasminskii's stochastic averaging principle from a new angle.

\subsection{Physical Motivation}\label{sec:motivation}  Consider the motion of a colloidal particle with small but nonzero mass $m>0$ suspended in a cylinder filled with a viscous fluid.  Its dynamics are given by the following scalar Langevin equation:
\beq{Bp}
m \ddot{x}_t^m = \big[F(x_t^m)- \big(\kappa_B \TT/ D(x_t^m)\big) \, \dot{x}_t^m \big] dt + \sqrt{2}\kappa_B \TT / \sqrt{D(x_t^m)} \dot{W}_t,
\eeq
where $x$, $\dot x$, and $\ddot x$ are the displacement,  velocity, and acceleration, resp.
$\kappa_B$ is the Boltzmann constant, $D(x)$ is a hydrodynamic diffusion coefficient due to effects of particle-wall interactions,
$\TT$ represents the temperature,
and $W_t$ is a standard real-valued Brownian motion. It is well-known that the small mass limit of $x^m$, as $m\to 0$,  leads to a first-order stochastic differential equation
\bea
dx_t = \big[ D(x_t)F(x_t)/(\kappa_B \TT) + \nabla_x D(x_t) \big]dt+ \sqrt{2 D(x_t)}dW_t.
\eea
Previously, in
\cite{HMVW15, VHBWB10, BVHWB11}, the temperature in \eqref{Bp} is assumed to be a constant. However, this assumption is often
unrealistic. In many micro-scale systems such as colloidal suspensions, microfluidic flows, and active fluids, the surrounding medium is far from thermal equilibrium and exhibits stochastic fluctuations, leading to time-varying thermal properties. In contrast, we model the environment as a fast-evolving stochastic system. Specifically, we assume $\TT=\TT(y)$,
introduce a fast-varying process $y_t^\e$ with $0<\e \ll 1$ to encode thermodynamic heterogeneity, and interpret $\TT(y)$ as the instantaneous temperature of the surrounding heat bath. The process $y_t^\e$ captures rapid environmental fluctuations that can be modeled
by an Ornstein-Uhlenbeck process
\beq{env}
dy_t^\e = \frac{1}{\e}
f(x_t^m,y_t^\e)dt +  \frac{g}{\sqe}
dB_t, \quad y_0^\e=y_0,
\eeq
or more general stochastic dynamics. Then \eqref{Bp} and \eqref{env} become a coupled dynamic system. Although one may treat $m$ and $\e$ as independent parameters by first letting $m\to 0$ to obtain the small-mass limit
as in the classical literature
and then letting $\e\to 0$ to further study the limiting behavior,
this
work focuses on the joint limit $m=m(\e)
\to 0$ as $\e \to 0$. To be specific and for the simplification of the discussion,
we consider $m=\e^2$ in what follows.

\subsection{The General Model}
Motivated by the thermodynamic heterogeneity described above, consider the 
\textit{nonautonomous fully-coupled slow-fast} stochastic system:
\beq{fast-slow}\left\{\barray
m \ddot{x}_t^m \ad = b(t,x_t^m, y_t^\e) -\la(t,x_t^m, y_t^\e) \dot{x}_t^m+ \sg(t,x_t^m, y_t^\e)\dot{W_t}, \\
dy_t^\e \ad = \frac{1}{\e} f(t,x_t^\e, y_t^\e)dt + \frac{1}{\sqe} g(t,x_t^\e, y_t^\e) d B_t, \\
x_0^m \ad = x_0\in \rr^{d_1},\, \dot{x}_0^m=v_0 \in \rr^{d_1},\; y_0^\e= y_0\in \rr^{d_2},
\earray\right.\eeq
where the functions $b: \rr^{d_1} \times \rr^{d_2} \to \rr^{d_1}$, $\la: \rr^{d_1} \times \rr^{d_2} \to \rr^{d_1\times d_1}$, and $\sg: \rr^{d_1} \times \rr^{d_2} \to \rr^{d_1 \times n_1}$ denote the force field, friction, and diffusion coefficient for the slow process $x_t^m$, respectively. The functions $f: \rr^{d_1} \times \rr^{d_2} \to \rr^{d_2}$ and $g: \rr^{d_1} \times \rr^{d_2} \to \rr^{d_2 \times n_2}$ are the drift and diffusion coefficients for the fast process $y_t^\e$. The processes $W_t$ and $B_t$ are independent standard Brownian motions of dimensions $n_1$ and $n_2$, respectively.

Denote by $\la^{-1}$ the inverse matrix of $\la$.
In \cite{Qia26},  Qian analyzed system \eqref{fast-slow} and derived a representation formula for $x_t^m$ based on integration-by-parts argument and Poisson equation associated with the fast dynamics $y_t^\e$.  Under a structural assumption that the effective diffusion coefficient $\la^{-1}(x,y)\sg(x,y)$ is independent of the fast variable $y$, it was shown that $x^m$ converges to $\bar x$ in probability, where $\bar x$ is the solution of an averaged stochastic differential equation with effective averaged drift and noise-induced coefficients, which are obtained by averaging coefficients with respect to the invariant measure of the fast process
with the slow variable held fixed; see \eqref{yt-x}. The independence of $\la^{-1}\sg$ from the fast variable plays a crucial role in applying pathwise integral estimates \cite{CF15} and in establishing convergence in probability. The main innovation
of this paper is to study the problem with
a \textit{nonautonomous} setting without imposing the structural restriction on the effective diffusion coefficient $\la^{-1}\sg$, and to investigate the limit behavior of the slow component.

\subsection{Main Result}

Our main result establishes the weak convergence of the slow component. We show that $x^m\cd$ \textit{converges weakly} to  $\bar x\cd$ in $C([0,T];\rr^{d_1})$, where $\bar x_t$ solves an averaged stochastic differential equations of the form
\beq{barx}
d\bar x_t = \big[(\lbar{\la^{-1}b})(t,\bar x_t)+ \bar S(t,\bar x_t)\big]dt + (\lbar{\la^{-1}\sg})(t,\bar x_t)dW'_t, \quad \bar x_0 =x_0 \in \rr^{d_1},
\eeq
for an $n_1$-dimensional  Brownian motion $W'$. The averaged coefficients in \eqref{barx} are defined as
\beqa{bar-b-sg}
(\lbar{\la^{-1}b})(t,x) \ad : = \int_{\rr^{d_2}} (\la^{-1}b)(t,x,y) \mu^{t,x}(dy), \\
(\lbar{\la^{-1}\sg})(t,x)\ad :=\sqrt{\int_{\rr^{d_2}} (\la^{-1}\sg)(\la^{-1}\sg)^\top(t,x,y)\mu^{t,x}(dy)},
\eeqa
with $(\la^{-1}\ell)(t,x,y):=\la^{-1}(t,x,y)\ell(t,x,y)$ for $\ell=b$ and $\sg$, $\sg^\top$ denoting the transpose of $\sg$, and
\beq{bar-S}
\bar{S}_i(t,x):=\int_{\rr^{d_2}} S_i(t,x,y) \mu^{t,x}(dy), \  S_i(t,x,y): = \frac{\partial}{\partial x_\ell}\big[\la^{-1}_{ij}(t,x,y)\big] M_{j\ell}(t,x,y),
\eeq
where $S(t,x,y)$ denotes the \textit{noise-induced drift}
with $M$ representing the solution to the Lyapunov equation $M \la^\top + \la M = \sg \sg^\top $, and $\mu^{t,x}(dy)$ denotes the unique invariant measure of the process $y^{t,x,y}$
(with frozen parameters $(t,x,y)$) satisfying
\beq{yt-x}
dy_{s}^{t,x,y}= f(t, x, y_s^{t,x,y}) ds + g(t, x, y_{s}^{x,y}) dB_s, \quad y_0^{t,x,y}=y \in \rr^{d_2},
\eeq
with $(t,x) \in [0,T] \times \rr^{d_1}$ being the frozen parameters.
For notational simplicity, with $\ell=b$ and $\sg$, we define
\beqa{def-ell-la}
\ell^\la(t,x,y) &\!\!\! :=\la^{-1}(t,x,y)\ell(t,x,y),\quad a^\la(t,x,y) :=\sg^\la(t,x,y) (\sg^\la)^\top(t,x,y)\\
M^{\partial \la}(t,x,y) & \!\!\!:=\nabla_x \la^{-1}(t,x,y)M(t,x,y).
\eeqa

Our main result is summarized as follows.

\begin{theorem}\label{thm:SK-avg} Suppose that \assmref{ass:gd-lip} $($given in  {\rm\S2}$)$
holds. Let $(x^m, y^\e)$ be the solution of the slow-fast stochastic system \eqref{fast-slow}. Under the  scaling $m=\e^2$, as $\e\to 0$, the process $x^m$ converges weakly to $\bar x$, where $\bar x$ is the unique solution of the averaged equation:
\bea\ad
d\bar x_t = \Big[\bar b^\la(t, \bar x_t)+ \bar M^{\partial \la}(t,\bar x_t) \Big]dt + \bar \sg^\la(t, \bar x_t)dW'_t, \quad
\bar x_0 =x_0,
\eea
with effective coefficients defined in \eqref{bar-b-sg} and \eqref{bar-S}.
\end{theorem}

The rest of the paper is organized as follows. \secref{sec:pre} introduces our notation, assumptions, and presents auxiliary results. \secref{sec:method} briefly illustrates the difficulties and gives a representation of the solution. In \secref{sec:SK}, we establish the Smoluchowski-Kramers approximation in nonequilibrium random environments. \secref{sec:num} provides numerical experiment for the example in \secref{sec:motivation}.

\section{Preliminaries}\label{sec:pre}
\subsection{Notation}
Let $T > 0$ denote a fixed terminal time. For any vector $a \in \mathbb{R}^{d_1}$, $|a|$ represents the standard Euclidean norm, while for a matrix $A \in \mathbb{R}^{d_1 \times d_1}$, $|A|$ denotes the corresponding induced operator norm. Throughout this manuscript, the symbol $C$ (possibly with subscripts) refers to a generic positive constant that is independent of the small parameters $m$ and $\e$. The specific value of $C$ may vary from line to line without explicit mention.

For $\ell=b,\sg$, we use the notations $[\la^{-1}\ell](x,y)$ and $\ell^\la(x,y)$ interchangeably to denote the product of $\la^{-1}(x,y) \ell(x,y)$. We denote the partial derivative of $\ell$ with respect to $x$ (or $y$) as $\nabla_x \ell$ ($\nabla_y \ell$). Time derivatives are denoted by $\partial_t$.

For a function $U\in C(\rr^{d_1})$, we define $|\cdot|_\infty := \sup_{x\in \rr^{d_1}} |U(x)|$. Let $\CS$ be a Polish space, we denote by $\CP(\CS)$ the space of probability measures on $\CS$, equipped with the topology of weak convergence. For a given function space, the subscript $b$ indicates boundedness in all variables, while the subscript $p$ indicates polynomial growth in the $v$-variable. In particular, for a function $Z\in L_p^\infty([0,T]\times \rr^{d_1}\times \rr^{d_2} \times \rr^{d_1})$,
there exists a constant $C, n_0>0$ such that for all $t\in [0,T]$,
$|Z(t,x,y,v)| \leq C(1+|v|^{n_0}),\; \forall\, x\in \rr^{d_1}, y\in \rr^{n_2}, v\in \rr^{d_1}$. For any $\vartheta>0$, we denote by $\mathcal{C}_b^\vartheta:=\mathcal{C}_b^{\vartheta}(\rr^{d_1})$ the classical \holder space, and by $\mathcal{C}_p^{\vartheta}:=\mathcal{C}_p^{\vartheta}(\rr^{d_1})$ with $0<\vartheta\leq 1$ the space of functions $U$ such that there exists a constant $C_0>0$,
$|U(v)|\leq C_0(1+|v|^{n_0}),\,\forall v \in \rr^{d_1}$ and $|U(v_1)-U(v_2)|\leq C_0(1+|v_1|^{n_0}+|\wdh v_2|^{n_0})|v_1-v_2|^{\vartheta}$ for all $v_1,v_2\in \rr^{d_1}$.

For $0<\al,\beta,\ga,\varsigma\leq 1$, the space $\mathcal{C}_{p}^{\al,\beta,\ga,\varsigma}:=\mathcal{C}_p^{\al,\beta,\ga,\varsigma}([0,T]\times\rr^{d_1}\times \rr^{d_2}\times\rr^{d_1})$ denotes the set of functions $Z$ such that $Z(\cdot,x,y,v)\in \mathcal{C}_b^\al([0,T])$, $Z(t,\cdot,y,v)\in \mathcal{C}_b^\beta(\rr^{d_1})$, $Z(t,x,\cdot,v)\in \mathcal{C}_b^\ga(\rr^{d_2})$, and $Z(t,x,y,\cdot)\in \mathcal{C}_p^\varsigma(\rr^{d_1})$. Finally, $C^k$ denotes the class of functions with continuous derivatives up to order $k$.

\subsection{Assumptions}
We impose the following explicit conditions for \eqref{fast-slow}.
\begin{ass}\label{ass:gd-lip}\rm{
\begin{itemize}
\item[(A1)] For any $t\in [0,T]$, the  mappings  $b(t,\cdot,\cdot):\rr^{d_1} \times \rr^{d_2} \to \rr^{d_1}$, $\la(t,\cdot,\cdot): \rr^{d_1} \times \rr^{d_2} \to \rr^{d_1 \times d_1}$, and $\sg(t,\cdot,\cdot): \rr^{d_1} \times \rr^{d_2} \to \rr^{d_1 \times n_1}$
are globally Lipschitz in $(x,y)$ and $\al$-\holder continuous in time with $\al\in (1/2,1)$. That is, there exists a constant $C>0$ such that for all $t,s\in [0,T]$,  $x_1, x_2\in \rr^{d_1}$, $y_1, y_2\in \rr^{d_2}$ and for $\ell=b, \la$ and $\sg$,
$|\ell(t,x_1,y_1)- \ell(s,x_2,y_2)|
\leq C(|t-s|^\al+ |x_1-x_2|+|y_1-y_2|).$
Moreover, the drift $b$ satisfies the linear growth condition:
$|b(t, x, y)| \leq C(1+|x|),\;\text{uniformly in } y.$

\item[(A2)] For each $t\in [0,T]$, $\la(t,\cdot,\cdot)\in C_b^{1,2}(\rr^{d_1} \times \rr^{d_2})$, and there exists a constant $\theta>0$ such that for all $\xi\in\rr^{d_1}$,
\bea\ad
\inf_{t\in [0,T]}
\inf_{(x,y)\in \rr^{d_1}\times \rr^{d_2}}\qv{\la(t, x,y)\xi, \xi}_{\rr^{d_1}} \geq \theta\, |\xi|^2.
\eea

\item[(A3)] The matrix $\sg:[0,T]\times \rr^{d_1} \times \rr^{d_2} \to \rr^{d_1\times n_1}$ is invertible and bounded.

\item[(B1)] For any $t\in [0,T]$, the function $f(t,\cdot,\cdot):\rr^{d_1}\times \rr^{d_2} \to \rr^{d_2}$ and $g(t,\cdot,\cdot): \rr^{d_1} \times \rr^{d_2} \to \rr^{d_2 \times n_2}$ are  bounded. Moreover, for $\ell=f$ and $g$, we have
\bea
|\ell(t, x_1, y_1)- \ell(s, x_2, y_2)| \ad \leq C(|t-s|^\al + |x_1-x_2|+|y_1-y_2|), \\
|\ell(t,x,y)| \ad \leq C,
\eea
for every $t,s\in [0,T]$, $x,x_1,x_2\in \rr^{d_1}$, and $y, y_1, y_2\in \rr^{d_2}$.
\item[(B2)] There exists a constant $\eta>0$ such that
\bea\!\!\!
\qv{f(t,x,y_1)-f(t,x,y_2), y_1-y_2}+|g(t,x,y_1)-g(t,x,y_2)|^2 \leq -\eta |y_1-y_2|^2,
\eea
for every $t\in [0,T]$, $x\in \rr^{d_1}$, and $y_1,y_2\in \rr^{d_2}$.
\end{itemize}
}
\end{ass}
\begin{rem}\label{rem:growth}
\rm{ From the  assumptions above, we know that
    \begin{itemize}
        \item[(1)] Conditions (A1) and (A2) imply that $b^\la$ is Lipschitz in $(x,y)$ and H\"{o}lder continuous in $t$ locally. That is, there exists a constant $C>0$ such that
        \beqa{loc-lip-b}\ad
        |b^\la(t,x_1,y_1)- b^\la(s,x_2, y_2)| \\
        \aad \leq C(1+|x_1|+|x_2|)(|t-s|^\al+|x_1-x_2|+|y_1-y_2|).
        \eeqa
        Moreover, $M^{\partial \la}$ and $\sg^\la$ defined in \eqref{def-ell-la} are uniformly bounded.
        \item[(2)]
        Assumption (B2) is a dissipative condition, which is used to guarantee the existence and uniqueness of the invariant measure for the process \eqref{yt-x} with frozen parameter. The boundedness  assumption is used for simplicity as truncation argument can be applied.
    \end{itemize}
}
\end{rem}

\subsection{Frozen $(t,x,y)$  Equations}
For a fixed triple $(t,x,y)\in [0,T]\times\rr^{d_1} \times\rr^{d_2}$,
recall that
$y_{s}^{t,x,y}$ is the unique solution of the following frozen $(t,x,y)$ equation:
\beq{frozen}
dy_{s}^{t,x,y}= f(t, x, y_s^{t,x,y}) ds + g(t, x, y_{s}^{t,x,y}) dB_s, \quad y_0^{t,x,y}=y \in \rr^{d_2}.
\eeq

We then have the following preliminary results.
\begin{lem}\label{lem:mom-y}
Suppose that {\rm(B1)} and {\rm(B2)} hold. Then, there exists a constant $C>0$ such that
$\sup_{\e \in (0,1]} \sup_{s\in [0,T]} \EE|y_s^\e|^2 \leq C$,
$\EE|y_s^{t,x,y}|^2 \leq e^{-\eta s} |y|^2 + C(1+|x|^2),$ and for any $s, t, t_1,t_2\in [0,T]$, $x,x_1,x_2\in \rr^{d_1}$, and $y,y_1,y_2 \in \rr^{d_2}$, we have
\bea
\EE\,|y_s^{t,x,y_1}-y_s^{t,x,y_2}|^2 \ad \leq e^{- 2\eta s} |y_1-y_2|^2 ,\\
\EE\, |y_{s}^{t_1,x_1,y} - y_{s}^{t_2,x_2, y}|^2 \ad \leq C(|t_1-t_2|^{2\al}+|x_1-x_2|^2).
\eea
\end{lem}

\begin{lem}\label{lem:avg-y} Let \assmref{ass:gd-lip} hold. For each $t\in [0,T]$ and $x\in \rr^{d_1}$, there exists continuous $d_1$-dimensional vectors $\bar b^\la(t, x), \bar{M}^{\partial \la}(t,x)$ and a continuous $\rr^{d_1\times n_1}$ matrix $\bar \sg^\la(t, x)$ such that for every $0\leq t \leq T$, $t_0 \geq 0$, $\tau \geq 0$, $x\in \rr^{d_1}$, and $y\in \rr^{d_2}$,
\bea\disp
\bigg|\EE \frac{1}{\tau}\int_{t_0}^{t_0+\tau} \ell(t, x,y_{s}^{t, x, y})ds - \bar \ell (t, x) \bigg|
\ad\!\!\! \leq K(\tau) (1+|x|^2+|y|^2), \\
\disp
\bigg|\EE \frac{1}{\tau} \int_{t_0}^{t_0+\tau} a^\la(t, x,y_{s}^{t, x, y})ds - \frac{1}{2}
\bar\sg^\la
(\bar \sg^\la)^\top
(t,x) \bigg| \ad\!\!\! \leq K(\tau) (1+|x|^2+|y|^2),
\eea
for $\ell=b^\la$ and $M^{\partial \la}$,
where $\lim_{\tau\to \infty} K(\tau)=0$ and $a^\la$ is defined in \eqref{def-ell-la}.
\end{lem}

The proof of \lemref{lem:avg-y} and \lemref{lem:mom-y} can be found in \cite[Section 3]{Feo21}. Thus, details are omitted. Let us define the following generators:
\beq{CL0}\barray
\CL_0\ad\!\!\!:=\CL_0(t,x,y,v)=-\la(t,x,y)v\cdot \nabla_v + \half \sg(t,x,y)\sg^\top(t,x,y) \Dl_v,\\
\CL_1\ad\!\!\!:=\CL_1(t, x, y,v)= v\cdot \nabla_x + b(t, x, y) \cdot \nabla_v, \\
\CL_2\ad\!\!\!:=\CL_2(t, x,y,v)=f(t, x,y)\cdot \nabla_y + \half g(t, x, y) g^\top(t, x,y) :: \Dl_y,
\earray\eeq
where $::$ is an operator defined as $A::E\stackrel{\Dl}{=} a_{ij} e_{ij}$ for two matrices $A=[a_{ij}], E=[e_{ij}]$. We consider the following frozen Ornstein-Uhlenbeck process $v_s^{t,x,y}$ satisfying
\beq{OU}
dv_s^{t,x,y} = -\la(t, x,y) v_s^{t,x,y}dt + \sg(t, x,y)dW_s, \quad v_0^{t,x,y}=v_0 \in \rr^{d_1},
\eeq
where $t\in [0,T], x\in \rr^{d_1}$ and $y\in \rr^{d_2}$ are regarded frozen parameters.

\subsection{Poisson Equations}
Consider the following Poisson equation:
\beq{Poi-eq}
\CL_0\, u(t,x,y,v) = - Z(t,x,y,v)
\eeq
where the $\CL_0$ was defined in \eqref{CL0}, and $(t,x,y)\in \rr_+\times \rr^{d_1} \times \rr^{d_2}$ are regarded as parameters. Note that $\CL_0$ is the infinitesimal generator of the  Ornstein-Uhlenbeck process $v_s^{t,x,y}$ with frozen parameter $(t,x,y)$.
Under \assmref{ass:gd-lip}, there exists a unique invariant measure $\nu^{t,x,y}(dv)$ of \eqref{OU} given by
\bea\disp\!\!\!
\nu^{t,x,y}(dv):=\rho(t,x,y,v)dv=\frac{1}{(2\pi)^{d_1/2} |M(t,x,y)|^{d_1/2}} \exp\Big\{ -\half v^\top M^{-1}(t,x,y)v\Big\}dv,
\eea
where the matrix $M(t,x,y)$ satisfies the following Lyapunov equation
\beq{lya-M}
M(t,x,y)\la^\top(t,x,y)+\la(t,x,y)M(t,x,y)=a(t,x,y),
\eeq
with $a(t,x,y):=\sg(t,x,y)\sg^\top(t,x,y)$ and it has a unique solution given by
\beq{M}
M(t,x,y)= \int_0^\infty e^{-s \la(t,x,y)} a(t,x,y) e^{-s\la^\top(t,x,y)} ds.
\eeq

We assume that the following ``centering condition'' on $Z$ holds: for every $t$ and $(x,y)\in \rr^{d_1\times d_2}$
\beq{cen-cond}
\int_{\rr^{d_1}} Z(t,x,y,v)\nu^{(t,x,y)}(dv) =
\int_{\rr^{d_1}} Z(t,x, y,v)\rho(t,x,y,v)dv =0.
\eeq
The following result was proved in \cite[Theorem 2.1]{RX21}, which gives a representation of the solution of  \eqref{Poi-eq} and which will be used in \secref{sec:SK}.

\begin{theorem}\label{thm:Poi}
Suppose assumption {\rm (A3)} holds, and assume  $\la,\sg\in \mathcal{C}_b^{\al,\beta,\ga}([0,T]\times \rr^{d_1}\times \rr^{d_2})$ with $\beta,\ga>0$. Then for every $Z\in \mathcal{C}_p^{\alpha, \beta, \ga,\varsigma}$ with $0 <\varsigma \leq 1$, there exists a unique solution of $u\in \mathcal{C}_p^{\alpha,\beta,\ga,\varsigma}\cap C^{0,0,0,2}$ to
equation \eqref{Poi-eq} satisfying
\bea
u(t, x, y)= \int_0^\infty \EE\, Z(t,x, y,v_s^{t,x,y})ds.
\eea
Moreover, for any $t>0$, $x\in \rr^{d_1}, y\in \rr^{d_1}$, and $v\in \rr^{d_1}$, we have
\bea
|u(t,x,y,v)|+|\nabla_v u(t,x,y,v)|+ |\nabla_v^2 u(t,x,y,v)| \leq C_0 (1+|v|^p),
\eea
where $C_0>0$ is a constant, independent of $\e$.
\end{theorem}

To use It\^{o}'s formula, we employ mollification arguments to compensate for the low regularity of the coefficients with respect to the variables $(t,x,y)$. Let $\pi_1: \rr\to [0,1]$, $\pi_2: \rr^{d_1} \to [0,1]$, and $\pi_3:\rr^{d_2} \to [0,1]$ be three smooth radial convolution kernel functions such that $\int_{\rr} \pi_1(r)dr =\int_{\rr^{d_1}} \pi_2(x)dx=\int_{\rr^{d_2}} \pi_3(y)dy =1$, and for any $k\geq 1$, there exists constants $C_k>0$ such that $\nabla \pi_1(r) \leq C_k \pi_1(r)$, $\nabla^k \pi_2(x) \leq C_k \pi_2(x)$, and $\nabla^k \pi_3(y) \leq C_k \pi_3(y)$. For every $n' \in \NN^*$, define
\bea
\pi_1^{n'}(r) := (n')^2 \pi_1((n')^2 r), \; \pi_2^{n'}(x) := (n')^{d_1} \pi_2(n' x), \;\text{ and } \; \pi_3^{n'}(y) := (n')^{d_2} \pi_3(n' y).
\eea

We define a mollifier $h$ with variable $(t,x,y)$ as
\beqa{def-hn}
h_{n'}(t,x,y,v) \ad:=h * \pi_1^{n'} * \pi_2^{n'} * \pi_3^{n'}(t,x,y,v)\\
\ad :=\int_{\rr^{1+d_1+d_2}} h(t-s,x-x',y-y',v) \pi_1^{n'}(s) \pi_2^{n'}(x') \pi_3^{n'}(y') dsdx'dy'.
\eeqa
If $h$ is twice continuously differentiable with respect to $v$, then $\nabla_v^\iota h_{n'} = (\nabla_v^i h)_{n'}$ for $\iota=1, 2$. In cases where mollification is required solely for the temporal variable $t$, we define $\pi_1^n(r):= n \pi_1(nr)$ and the corresponding approximation:
\beq{hn}\barray
h_n(t,x,y,v)=h* \pi_1^n (t,x,y,v)=\int_{\rr} h(t-s,x,y,v)\pi_1^n(s)ds
\earray\eeq

The following lemma summarizes the standard approximation results used repeatedly in this work. Since the proof follows by standard arguments, we omit it and refer the reader to \cite{RX21}.

\begin{lem}\label{lem:app-err}
Let $h\in \mathcal{C}_p^{\al,1,1,0}$ with $\al\in (1/2,1)$ and define $h_{n'}, h_n$ by \eqref{def-hn} and \eqref{hn}. Then, for every $v\in \rr^{d_1}$, we have
\bea
\|h(\cdot,\cdot,\cdot,v)-h_{n'}(\cdot,\cdot,\cdot,v)\|_\infty \ad \leq C_0\, [(n')^{-2\al}+(n')^{-1}](1+|v|^p), \\
\|\partial_t h_{n'}(\cdot,\cdot,\cdot,v)\|_\infty \ad \leq C_0\, (n')^{2-2\al}(1+|v|^p), \\
\|\nabla_x h_{n'}(\cdot,\cdot,\cdot,v)\|_\infty+ \|\nabla_y h_{n'}(\cdot,\cdot,\cdot,v)\|_\infty \ad \leq C_0\, (1+|v|^p), \\
\|\nabla_y^2 h_{n'}(\cdot,\cdot,\cdot,v)\|_\infty \ad\leq C_0\, n' (1+|v|^p),
\eea
and
\bea
\|h(\cdot,\cdot,\cdot,v)-h_n(\cdot,\cdot,\cdot,v)\|_\infty \ad \leq C_0 n^{-\al}(1+|v|^p), \\
\|\partial_t h_n(\cdot,\cdot,\cdot,v)\|_\infty \ad  \leq C_0 n^{1-\al}(1+|v|^p),
\eea
where $C_0>0$ is a
constant independent of $n$ and $n'$.
\end{lem}

\section{Representation of the Solution} \label{sec:method}

We briefly illustrate the essential difficulties; see \cite[Section 2]{Qia26} for a more detailed discussion.
To begin, we consider the solution representation of $x^m$ in integral form. For simplicity, we assume all functions in \eqref{fast-slow} are time-independent for the moment. Existing works such as \cite{CF15}, typically rely on a ``mild representation'' of $x^m$, derived
using a variation-of-constant formula. In specific, for any $0 \leq s \leq t \leq T$ and $\e>0$, define the velocity $\wdt v_t^m:=\dot{x}_t^m$ and
\beq{def-Am}\barray
A^m(t,s) := \frac{1}{m} \int_s^t \la(x_s^m, y_s^\e)ds, \quad A^m(t):= A^m(t,0).
\earray\eeq
From \eqref{fast-slow}, $\wdt v_t^m$ satisfies the equation
\bea\ad
d\wdt v_t^m = \frac{1}{m} b(x_t^m, y_t^\e)dt-\frac{1}{m}\la(x_t^m, y_t^\e)\wdt v_t^m dt +\frac{1}{m} \sg(x_t^\e, y_t^\e)dW_t.
\eea
From the variation-of-constant formula above, we have
\beq{vm}
\wdt v_t^m = v_0 e^{-A^m(t)} +\frac{1}{m} \int_0^t e^{-A^m(t,s)} b(x_s^m, y_s^\e) ds + \frac{1}{m} e^{-A^m(t)} \int_0^t e^{A^m(s)}\sg(x_s^m, y_s^\e)dW_s.
\eeq
Taking integration from $0$ to $t$ for $\wdt v_s^m$ given in \eqref{vm}, we can obtain a mild representation form of $x_t^m$. In \eqref{vm}, the essential difficulty lies in the following term:
\beq{eA-intW}
e^{-A^m(t)} \int_0^t e^{A^m(s)} \sg(x_s^m, y_s^\e)dW_s.
\eeq
As shown in \cite{Qia26}, the main difficulty is that the factor $e^{-A^m(t)}$ cannot be moved inside the stochastic integral
because $e^{-A^m(t)}$ is not adapted. Thus, it cannot be handled directly using \ito calculus or estimated via the \BDG inequality. In the absence of $y^\e$, Cerrai and Freidlin \cite{CF15} treated \eqref{eA-intW} as a pathwise integral and obtained estimates
%via
using integration by parts. However, when $y^\e$ is present, the integration by parts argument requires applying \ito formula, which leads
%back
to another stochastic integral of the same type as \eqref{eA-intW}. This circularity prevents a direct pathwise analysis and complicates the study of the limiting behavior of $x^m$ in the fully coupled setting, where moment bounds and tightness of $x^m$ are essential.

Here, we overcome this difficulty by exploiting the Poisson equation associated with an Ornstein-Uhlenbeck process. We introduce a rescaled velocity $v_t^m=\sqrt{m}\,\dot{x}_t^m$. Then, system \eqref{fast-slow} can be written as
\beq{v-sys}\left\{\barray
dx_t^m \ad = \frac{1}{\sqm} v_t^m dt \\
dv_t^m \ad = \frac{1}{\sqm} b(t, x_t^m, y_t^\e)dt - \frac{1}{m}\la(t, x_t^m, y_t^\e) v_t^m dt +\frac{1}{\sqm} \sg(t, x_t^m, y_t^\e)dW_t \\
dy_t^\e \ad = \frac{1}{\e}f(t, x_t^m, y_t^\e)dt + \frac{1}{\sqe} g(t, x_t^m, y_t^\e)dB_t.
\earray\right.\eeq
Since $m=\e^2$, the process $v_t^m$ is faster than both $y_t^\e$ and $x_t^m$.
Define $\Phi(t,x,y,v):=\la^{-1}(t,x,y)v$. Then the definition of $\CL_0$ implies that
\beq{Poi0}
\CL_0\,\Phi(t, x, y, v)=-v.
\eeq
Since $\lambda$ exhibits low regularity with respect to the temporal variable $t$, we mollify $\lambda^{-1}$ as $\lambda_n^{-1}$ and define the auxiliary function $\Phi_n(t,x,y,v) := \lambda_n^{-1}(t,x,y)v$. This construction ensures that $\Phi_n$ possesses sufficient regularity to justify the application of It\^o's formula.
Because $\lambda(t,\cdot,\cdot) \in C^{1,2}$ in the spatial and environmental variables, the original function $\Phi$ already maintains the requisite regularity with respect to $x$ and $y$. Applying It\^o's formula to the process $\Phi_n(t,x_t^m, y_t^\epsilon, v_t^m)$, we obtain:
\bea\ad
\Phi_n(t, x_t^m, y_t^\e,v_t^m)\\
\aad  = \Phi_n(0, x_0,y_0, v_0) + \int_0^t \partial_s \Phi_n(s, x_s^m, y_s^\e, v_s^m) ds \\
\aad \quad + \int_0^t \frac{1}{m}\CL_0 \Phi_n(s, x_s^m,y_t^\e, v_s^\e)+ \frac{1}{\sqm} \CL_1 \Phi_n(s, x_s^m,y_s^\e, v_s^m) + \frac{1}{\e} \CL_2\Phi_n(x_s^m, y_s^\e, v_s^\e)ds\\
\aad \quad + \frac{1}{\sqm}\int_0^t \nabla_v \Phi_n(s, x_s^m,y_s^\e, v_s^\e)\sg(s, x_s^m,y_s^\e)dW_s \\
\aad\quad +  \frac{1}{\sqe} \int_0^t \nabla_y \Phi_n(s, x_s^m,y_s^\e,v_s^\e) g(s, x_s^m, y_s^\e)dB_s.
\eea
Multiplying $\sqm$ to both sides above and noting \eqref{Poi0} and \eqref{v-sys}, we obtain
\begingroup
\allowdisplaybreaks
\begin{align}
\label{xtm-1}
x_t^m \ad = x_0+\frac{1}{\sqm} \int_0^t v_s^m ds \\
\ad  =x_0 -\frac{1}{\sqm} \int_0^t \CL_0 \Phi(s, x_s^m,y_s^\e, v_s^m) ds \notag\\
\ad =x_0 -\frac{1}{\sqm} \int_0^t \CL_0 \big[\Phi(s,x_s^m y_s^\e, v_s^m) -\Phi_n(s,x_s^m, y_s^\e, v_s^m)\big] ds \notag \\
\aad \qquad -\frac{1}{\sqm} \int_0^t \CL_0 \Phi_n(s,x_s^m, y_s^\e, v_s^m) ds \notag\\
\ad = x_0 + \frac{1}{\sqm} \int_0^t \CL_0 \big[\Phi_n(s,x_s^m, y_s^\e, v_s^m) -\Phi(s,x_s^m, y_s^\e, v_s^m)\big] ds \notag\\
\aad \quad + \sqm \big[ \Phi_n(0, x_0, y_0,v_0)- \Phi_n(t, x_t^m, y_t^\e, v_t^m)\big] + \sqm \int_0^t \partial_s \Phi_n(s,x_s^m,y_s^\e, v_s^m) ds \notag\\
\aad\quad + \int_0^t \CL_1 \Phi_n(s, x_s^m,y_s^\e, v_s^m) + \frac{\sqm}{\e} \CL_2\Phi_n(s, x_s^m,y_s^\e, v_s^m) ds \notag \\
\aad \quad + \int_0^t \nabla_v \Phi_n(s,x_s^m,y_s^\e,v_s^m) \sg(s,x_s^m,y_s^\e) dW_s \notag
\\
\aad \quad + \frac{\sqm}{\sqe} \int_0^t \nabla_y \Phi_n(s,x_s^m,y_s^\e,v_s^m) g(s,x_s^m,y_s^\e)dB_s \notag.
\end{align}
\endgroup

\begin{rem}\rm{
To ensure the limit of the last
term above to be zero, we impose the scaling $m = \e^{1+2\varrho}$ for any $\varrho > 0$, which implies that the ratio $\sqrt{m}/\sqrt{\e} = \e^{\varrho}$ vanishes as $\e \to 0$. Throughout this work, we use $\varrho = 1/2$ for simplicity, yielding the critical scaling $m = \e^2$.}% in \eqref{scale}.}
\end{rem}

Henceforth, we adopt this scaling and denote the solution to
%the
system \eqref{v-sys} by $(x_t^\e, y_t^\e, v_t^\e)$, thereby suppressing the explicit dependence on the parameter $m$. Under this convention, expanding $\CL_1$ and $\CL_2$, the representation in \eqref{xtm-1} reduces to:
\begingroup
\allowdisplaybreaks
\begin{align}\label{xte}
x_t^\e \ad = x_0 +\int_0^t \la^{-1}(s,x_s^\e,y_s^\e) b(s,x_s^\e,y_s^\e)ds + \int_0^t \la^{-1}(s,x_s^\e,y_s^\e) \sg(s,x_s^\e,y_s^\e)dW_s \notag \\
\aad \quad  +\int_0^t \nabla_x\la^{-1}(s,x_s^\e,y_s^\e) \cdot (v_s^\e)^2 ds \notag \\
\aad\quad + \int_0^t \big[\la_n^{-1}(s,x_s^\e,y_s^\e) -\la^{-1}(s,x_s^\e, y_s^\e)\big] b(s, x_s^\e,y_s^\e)ds \notag\\
\aad\quad + \int_0^t \big[\la_n^{-1}(s, x_s^\e, y_s^\e)-\la^{-1}(s,x_s^\e, y_s^\e) \big]\sg(s,x_s^\e, y_s^\e) dW_s \notag \\
\aad\quad + \int_0^t  \big[ \nabla_x \la_n^{-1}(s,x_s^\e, y_s^\e)-\nabla_x \la^{-1}(s,x_s^\e, y_s^\e)\big] \cdot (v_s^\e)^2 ds  \notag \\
\aad \quad +\frac{1}{\e} \int_0^t \CL_0 \big[\Phi_n(s, x_s^\e, y_s^\e, v_s^\e) - \Phi(s, x_s^\e, y_s^\e, v_s^\e)\big] ds   \notag \\
\aad\quad +\e \big[\Phi_n(0,x_0, y_0, v_0) - \Phi_n(t,x_t^\e , y_t^\e,v_t^\e)\big] + \e\,\int_0^t \partial_s \Phi_n(s,x_s^\e,y_s^\e,v_s^\e)ds  \notag \\
\aad \quad + \int_0^t \Big[\nabla_y \la_n^{-1}(s,x_s^\e,y_s^\e) f(s,x_s^\e,y_s^\e)v_s^\e \notag \\
\aad \qquad\qquad+ \half g(s,x_s^\e, y_s^\e) g^\top(s,x_s^\e, y_s^\e) \nabla_{y}^2 \la_n^{-1}(s,x_s^\e,y_s^\e) v_s^\e \Big] ds  \notag \\
\aad \quad + \sqe \int_0^t \nabla_y \la_n^{-1}(s,x_s^\e,y_s^\e)g(s, x_s^\e, y_s^\e) v_s^\e dB_s.
\end{align}
\endgroup
% \red{Is it possible to shorten the above multi-lines some??}

The second line in \eqref{xte}, involving the quadratic rescaled velocity term $(v_s^\e)^2$, represents the mechanism through which the \textit{noise-induced drift} emerges in the small-mass limit; see \cite{HMVW15}. Following the approach developed in \cite[Section 3]{XY22}, we handle this term by introducing the following Poisson equation:
\beq{Poi-Psi}
\CL_0 \Psi(t, x,y,v) = -\nabla_x \la^{-1}(t,x,y)[v^2-M(t,x,y)].
\eeq
\begin{rem}\label{rem:grow-Psi}{\rm By \cite{XY22}, the right-hand side (RHS) of \eqref{Poi-Psi} satisfies the ``centering condition'' \eqref{cen-cond}. From \thmref{thm:Poi} and recall \eqref{Poi-Psi}, we have the $\Psi\in \mathcal{C}^{\al,1,1,0}\cap  C^{0,0,0,2}$ and
$|\Psi(t,x,y,v)|+ |\nabla_v \Psi(t,x,y,v)|+ |\nabla_v^2 \Psi(t,x,y,v)|\leq C_0(1+|v|^2).$
}
\end{rem}

Denote by $\Psi_{n'}$
the mollification of the solution $\Psi$ to the Poisson equation \eqref{Poi-Psi} for some $n'\in \NN$. Taking integration on both sides of \eqref{Poi-Psi} from $0$ to $t$ and applying It\^{o}'s formula to the smoothed process $\Psi_{n'}(t, x_t^\e, y_t^\e, v_t^\e)$, we obtain:
\begingroup
\allowdisplaybreaks
\begin{align}
\label{ito-Psi}\ad
\int_0^t \nabla_x \la^{-1}(s,x_s^\e,y_s^\e) \big[(v_s^\e)^2- M(s, x_s^\e, y_s^\e) \big] ds = -\int_0^t \CL_0 \Psi(x_s^\e, y_s^\e, v_s^\e)ds \notag\\
\aad =  \int_0^t \CL_0\big[\Psi_{n'}(s,x_s^\e,y_s^\e,v_s^\e)- \Psi(s,x_s^\e,y_s^\e,v_s^\e)\big]  ds -\int_0^t \CL_0 \Psi_{n'}(s,x_s^\e,y_s^\e,v_s^\e) ds \notag\\
\aad = \int_0^t \CL_0\big[\Psi_{n'}(s,x_s^\e,y_s^\e,v_s^\e)- \Phi(s,x_s^\e,y_s^\e,v_s^\e)\big]  ds \\
\aad\quad +  \e^2 \big[\Psi_{n'}(0,x_0, y_0, v_0) - \Psi_{n'}(t,x_t^\e, y_t^\e, v_t^\e)\big] + \e^2 \int_0^t \partial_s \Psi_{n'}(s,x_s^\e,y_s^\e,v_s^\e) ds \notag \\
\aad \quad + \e \int_0^t \Big[\CL_1 \Psi_{n'}(s,x_s^\e, y_s^\e, v_s^\e) + \CL_2 \Psi_{n'}(s,x_s^\e, y_s^\e, v_s^\e) \Big] ds  \notag\\
\aad \quad + \e \int_0^t \nabla_v \Psi_{n'}(s,x_s^\e, y_s^\e,v_s^\e) \sg(s,x_s^\e, y_s^\e)dW_s \notag\\
\aad\quad + \e^{3/2} \int_0^t \nabla_y \Psi_{n'}(s,x_s^\e, y_s^\e, v_s^\e) g(s,x_s^\e, y_s^\e)dB_s.\notag
\end{align}
\endgroup

We emphasize that a crucial observation is that the representation of $x_t^\e$ in \eqref{xte} does not immediately ensure the convergence of the eighth and ninth lines to zero, as the moments of the rescaled velocity process $v_s^\e$ are merely bounded rather than vanishing; see Lemma \ref{lem:mom-v}. To circumvent this difficulty, we need to further employ the Poisson equation technique. Specifically, we define
\beqa{def-Fn}
F_n(t,x,y)\ad\!\!\! :=\nabla_y \la_n^{-1}(t,x,y) f(t, x,y)+ \half g(t, x,y)g^\top(t, x, y) \nabla_y^2 \la_n^{-1}(t,x,y),\\
F(t,x,y)\ad\!\!\! :=\nabla_y \la^{-1}(t,x,y) f(t, x,y)+ \half g(t, x,y)g^\top(t, x, y) \nabla_y^2 \la^{-1}(t,x,y), \\
\Upsilon(t, x,y,v)\ad\!\!\!:=\la^{-1}(t,x,y) F(t, x, y) v.
\eeqa
We then finally consider the following Poisson equation
$\CL_0 \Upsilon(t, x,y,v)=-F(t, x, y)v$.
Since $\la(t,\cdot,\cdot)\in C^{1,2}$ and $f(t,\cdot,\cdot),g(t,\cdot,\cdot) \in \mathcal{C}^{1,1}$, we have $F(t,\cdot,\cdot)\in \mathcal{C}^{1,1}$. By \thmref{thm:Poi}, this implies that $\Upsilon$ is $\al$-\holder in time and Lipschitz continuous in $(x,y)$. Again, to apply the \ito formula, we mollify $\Upsilon$ as $\Upsilon_{n'}$. Applying the \ito formula to $\Upsilon_{n'}(t, x_t^\e, y_t^\e, v_t^\e)$ and rearranging terms, we obtain
\beqa{ito-Ups}\ad
\int_0^t F(s, x_s^\e,y_s^\e) \cdot v_s^\e ds = -\int_0^t \CL_0 \Upsilon(s, x_s^\e,y_s^\e,v_s^\e) ds \\
\aad =-\int_0^t \CL_0 \Upsilon_{n'}(s,x_s^\e,y_s^\e,v_s^\e) ds + \int_0^t \CL_0 \big[\Upsilon_{n'}(s,x_s^\e,y_s^\e,v_s^\e)- \Upsilon(s,x_s^\e,y_s^\e,v_s^\e)\big] ds \\
\aad = \int_0^t \CL_0 \big[\Upsilon_{n'}(s,x_s^\e,y_s^\e,v_s^\e)- \Upsilon(s,x_s^\e,y_s^\e,v_s^\e)\big] ds \\
\aad\quad +  \e^2 \big[\Upsilon_{n'}(0, x_0,y_0,v_0)- \Upsilon_{n'}(t, x_t^\e, y_t^\e,v_t^\e)\big]  \\
\aad\quad +\e^2 \int_0^t \partial_s \Upsilon_{n'}(s,x_s^\e,y_s^\e,v_s^\e)ds + \e \int_0^t \big[ \CL_1 + \CL_2 \big]\Upsilon_{n'}(s, x_s^\e,y_s^\e,v_s^\e) ds\\
\aad\quad + \e \int_0^t \nabla_v \Upsilon_{n'}(s, x_s^\e, y_s^\e, v_s^\e) \sg(s, x_s^\e, y_s^\e)dW_s \\
\aad\quad + \e^{3/2} \int_0^t \nabla_y \Upsilon_{n'}(s, x_s^\e, y_s^\e, v_s^\e) g(s, x_s^\e, y_s^\e) dB_s.
\eeqa

By integrating the representations in \eqref{xte}, \eqref{ito-Psi}, and \eqref{ito-Ups}, we arrive at the following decomposition for the solution $x_t^\e$:
\begingroup
\allowdisplaybreaks
\begin{align}\label{xe2}
x_t^\e \ad =x_0  + \int_0^t \big[ b^{\la}(s, x_s^\e,y_s^\e) + M^{\partial \la}(s, x_s^\e, y_s^\e) \big] ds + \int_0^t \sg^{\la}(s,x_s^\e,y_s^\e)dW_s \notag\\
\aad \quad + R_{0,t}^{\e,n,n'} + \int_0^t \big[ (b^{\la_n}- b^{\la})(s, x_s^\e, y_s^\e)+(M^{\partial\la_n} -M^{\partial \la})(s,x_s^\e,y_s^\e)\big] ds \notag\\
\aad \quad +\int_0^t [F_n-F](s,x_s^\e,y_s^\e,v_s^\e)\cdot v_s^\e ds + \int_0^t (\sg^{\la_n}-\sg^\la)(s,x_s^\e,y_s^\e)dW_s \notag\\
\aad \quad + \frac{1}{\e}\int_0^t \CL_0 \big[\Phi_n(s,x_s^\e, y_s^\e, v_s^\e)- \Phi(s,x_s^\e, y_s^\e, v_s^\e)\big] ds \\
\aad \quad +\int_0^t \CL_0[\Psi_{n'}(s,x_s^\e,y_s^\e,v_s^\e)-\Psi(s,x_s^\e,y_s^\e,v_s^\e)] ds \notag\\
\aad\quad + \int_0^t \CL_0 [\Upsilon_{n'}(s,x_s^\e,y_s^\e,v_s^\e)- \Upsilon_n(s,x_s^\e,y_s^\e,v_s^\e)] ds  \notag \\
\aad \quad + \int_0^t \e\, \partial_s \Phi_n(s,x_s^\e,y_s^\e,v_s^\e)+ \e^2 \partial_s [\Psi_{n'}+\Upsilon_{n'}](s,x_s^\e, y_s^\e, v_s^\e) ds \notag\\
\aad\quad + \int_0^t \e \, \Big\{ \CL_1 [\Psi_{n'}+\Upsilon_{n'}](s, x_s^\e, y_s^\e, v_s^\e)+ \CL_2 [\Psi_{n'}+\Upsilon_{n'}](s, x_s^\e, y_s^\e, v_s^\e) \Big\} ds \notag\\
\aad \quad + \int_0^t \Big\{ \e\, \nabla_v[\Psi_{n'}+\Upsilon_{n'}](s, x_s^\e, y_s^\e, v_s^\e) \sg(s, x_s^\e, y_s^\e) \Big\} dW_s  \notag \\
\aad\quad +\int_0^t \Big\{ \sqe\, \nabla_y \la_n^{-1}(s, x_s^\e,y_s^\e) g(s, x_s^\e, y_s^\e) v_s^\e \notag\\
\aad\quad + \e^{3/2}\, \nabla_y[\Psi_{n'}+\Upsilon_{n'}](s, x_s^\e, y_s^\e, v_s^\e) g(s, x_s^\e, y_s^\e) \Big\} dB_s \notag\\
\aad =: x_0+\int_0^t b^\la(s,x_s^\e, y_s^\e) + M^{\partial \la}(s,x_s^\e, y_s^\e) ds + \int_0^t \sg^\la(s, x_s^\e, y_s^\e)dW_s \notag\\
\aad\quad + R_{0,t}^{\e,n,n'} + \sum_{i=1}^{10} I_i^{\e,n,n'}(t), \notag
\end{align}
\endgroup
where $R_{0,t}^{\e,n,n'}$ is defined as
\beqa{Rt}
R_{0,t}^{\e, n,n'} \ad\!\!\!: = \e[\la_n^{-1}(0,x_0,y_0)v_0-\la_n^{-1}(t,x_t^\e,y_t^\e) v_t^\e] \\
\aad + \e^2 [\Upsilon_{n'}(0,x_0, y_0,v_0)-\Upsilon_{n'}(t,x_t^\e,y_s^\e,v_t^\e)] \\
\aad+ \e^2 \big[\Psi_{n'}(0,x_0, y_0, v_0) - \Psi_{n'}(t,x_t^\e, y_t^\e, v_t^\e) \big],
\eeqa
and the auxiliary coefficients $b^{\lambda_n}$, $M^{\partial\lambda_n}$, and $\sigma^{\lambda_n}$ are defined in \eqref{def-ell-la}, with the original friction matrix $\lambda$ replaced by its mollified counterpart $\lambda_n$.
We shall demonstrate that the remainder term $R_{0,t}^{\e, n, n'}$ and $I_i^{\e, n, n'}(t)$ for $i=1, \dots, 10$ vanish as $\epsilon \to 0$ (with $n, n' \to \infty$). For the sake of notational consistency, we retain the superscripts $n$ and $n'$ for all terms $I_i^\e$, notwithstanding that some components may not depend on both parameters simultaneously.

\section{Smoluchowski-Kramers Approximation in Random Environments} \label{sec:SK}
To prove the limiting dynamics of $x^\e$, we use
the technique of Khasminskii \cite{Kha68} by introducing auxiliary processes $(\wdt x_t^\e, \wdt y_t^\e)$ and consider a partition of interval $[0,T]$ into subintervals $[k\dl_\e, (k+1)\dl_\e]$ with length $\dl_\e$ for $ k=0,\dots, N-1$, where $\dl_\e \to 0$ as $\e \to 0$.
We construct auxiliary process $\wdt y^\e$ by
\bea\disp
\wdt y^\e_t =\wdt y_{k\dl_\e}^\e  + \frac{1}{\e} \int_{k\dl_\e}^{t} f \left(x^\e_{k\dl_\e}, \wdt y^\e_s \right) ds + \frac{1}{\sqe} \int_{k\dl_\e}^t g\left(x_{k\dl_\e}^\e, \wdt y_s^\e \right) dB_s, \quad t\in [k\dl_\e, (k+1)\dl_\e),
\eea
that is, for any $t\in [0,T]$,
\bea\ad
\wdt y_t^\e =y_0 + \frac{1}{\e} \int_0^t f\big(x_{s(\dl_\e)}^\e, \wdt y_s^\e \big) ds + \frac{1}{\sqe} \int_0^t g \big(x_{s(\dl_\e)}^\e, \wdt y_s^\e \big) d B_s.
\eea
where $s(\dl_\e) =\lfloor \dl_\e/\e \rfloor
\dl_\e$ and $\lfloor \dl_\e/\e \rfloor$ is the integer part of $s/\dl_\e$. The fraction part is denoted by $\{\dl_\e/\e\}:=\dl_\e/\e- \lfloor \dl_\e/\e \rfloor$. From \eqref{xe2}, we also define the process $\wdt x_s^\e$ by
\beqa{wdt-x}
\wdt x_t^\e \ad = x_0 + \int_0^t b^\la \left(s(\dl_\e), x_{s(\dl_\e)}^\e, \wdt y_s^\e \right)  + M^{\partial \la}\left(s(\dl_\e), x_{s(\dl_\e)}^\e, \wdt y_s^\e \right)ds \\
\aad \quad + \int_0^t \sg^\la \left(s(\dl_\e), x_{s(\dl_\e)}^\e, \wdt y_s^\e\right) dW_s + R_{0,t}^{\e,n,n'}+ \sum_{i=1}^{10} I_{i}^{\e,n,n'}(t).
\eeqa

\subsection{A priori estimates}
We first obtain uniform estimates for moments of $v_s^\e$.
\begin{lem}\label{lem:mom-v}
Let $p\geq 2$, then there exits a constant $C>0$ $($independent of $\e$$)$ such that
\bea\ad
\EE\bigg[\sup_{t\in [0,T]}|v_t^\e|^p \bigg]\leq C(1+|v_0|^p),
\eea
where the constant $C$ may depend on $p,T,x_0, y_0,v_0,\theta$.
\end{lem}
\begin{proof}
The proof follows directly from \cite[Lemma 1]{Ver97}, so the details are omitted.
\end{proof}

\begin{lem}\label{lem:mom-x}
Let $p\geq 2$. Then there exists a constant $C>0$ such that $\forall\,\e>0$,
\beqa{mom-x}\disp
\EE\bigg[\sup_{t\in [0,T]}|x_t^\e|^p \bigg] \leq C(1+|x_0|^p)\; \text{ and }\;
\EE\bigg[\sup_{t\in[0,T]}|\wdt x_s^\e|^p \bigg] \ad \leq C(1+|x_0|^p).
\eeqa
\end{lem}

\begin{proof}
From \eqref{xe2}, it follows
\bea\disp
\EE\bigg(\sup_{t\in [0,T]} |x_t^\e|^p \bigg) \ad \leq 14^{p-1}\, \bigg\{ |x_{0}|^p + \EE\sup_{t\in [0,T]}\bigg|\int_0^t b^\la(s,x_s^\e, y_s^\e) + M^{\partial \la}(s,x_s^\e, y_s^\e) ds \bigg|^p \\
\aad\qquad\qquad\quad + \EE\sup_{t\in [0,T]}\bigg|\int_0^t \sg^\la(s,x_s^\e,y_s^\e)dW_s \bigg|^p \\
\aad\qquad \qquad\quad + \EE\sup_{t\in [0,T]}|R_{0,t}^{\e,n,n'}|^p + \sum_{i=1}^{10} \EE\bigg(\sup_{t\in [0,T]}|I_i^{\e,n,n'}(t)|^p\bigg)\bigg\}.
\eea
By the definition of $\Phi_n,\Psi_{n'}$, and $\Upsilon_{n'}$ in \secref{sec:method} and \remref{rem:grow-Psi}, we have
\beqa{EE-Rt}\disp
\EE\sup_{t\in [0,T]}|R_{0,t}^{\e,n,n'}|^p %\\
\ad\!\! 
\leq 6^{p-1}\, \Big(\e^p\,|\la_n^{-1}(0,x_0,y_0)v_0|^p +\e^{p}\,\EE\sup_{t\in [0,T]} |\la_n^{-1}(t,x_t^\e,y_t^\e)v_t^\e|^p \\
\aad
+ \e^{2p}\, |\Psi_{n'}(0,x_0,y_0,v_0)|^p  + \e^{2p} \, \EE\sup_{t\in [0,T]} |\Psi_{n'}(t,x_t^\e, y_t^\e,v_t^\e)|^p  \\
\aad + \e^{2p} \, |\Upsilon_{n'}(0,x_0,y_0,v_0)|^p + \e^{2p} \, \EE\sup_{t\in [0,T]}|\Upsilon_{n'}(t, x_t^\e, y_t^\e, v_t^\e)|^p \Big) \\
\aad \leq C_{p,T,\theta} \bigg(\e^p\, |v_0|^p + \e^p\, \EE\sup_{t\in [0,T]}|v_t^\e|^p +\e^{2p}\,\EE\sup_{t\in [0,T]}|v_t^\e|^{2p} \bigg) \\
\ad\!\! \leq C_{p,T,\theta}\, \e^p\, \,(1+|v_0|^p+|v_0|^{2p}).
\eeqa
Consequently, we have
\beq{Rt-p}
\lim_{\e\to 0} \EE\sup_{t\in [0,T]}|R_{0,t}^{\e,n,n'}|^p =0.
\eeq
By the \holder inequality and the boundedness of $\la$ and $\sg$, we obtain
\bea\ad
\EE\sup_{t\in [0,T]} \bigg|\int_0^t b^\la(s,x_s^\e,y_s^\e) + M^{\partial \la}(s,x_s^\e,y_s^\e) ds \bigg|^p \\
\aad \leq C_{p,T,\theta}\, \int_0^T \bigg(1+\EE\sup_{s\leq t} |x_s^\e|^p \bigg) dt.
\eea
Moreover, by \remref{rem:growth}, the \BDG inequality implies
\bea\ad
\EE\sup_{t\in [0,T]}\bigg|\int_0^t \sg^\la(s,x_s^\e,y_s^\e) dW_s \bigg|^p \leq \EE\bigg(\int_0^T |\sg^\la(s,x_s^\e,y_s^\e)|^2 ds \bigg)^{p/2} \leq C_{p,T,\theta}.
\eea
We now proceed to estimate $I_i^{\e,n,n'}(t)$ for $i=1,\dots,10$. For the term $I_1^{\e,n,n'}$, noting that $\nabla_x \la_n^{-1} = (\nabla_x \la^{-1})_n$, \lemref{lem:app-err}  yields that
\beq{I1}\barray\ad
\EE\sup_{t\in [0,T]}|I_1^{\e,n,n'}(t)|^p \\
\aad =\EE\sup_{t\in [0,T]} \bigg| \int_0^t (b^{\la_n}-b^\la)(s,x_s^\e,y_s^\e) + (M^{\partial \la_n} - M^{\partial \la})(s,x_s^\e, y_s^\e) \bigg|^p \\
\aad \leq C_{p,T,\theta}\, n^{-\al p} \bigg(1+\int_0^T \EE \sup_{s\leq t}|x_s^\e|^p dt \bigg).
\earray\eeq
For $I_2^{\e,n,n'}$, since $\nabla_y^\iota \la_n^{-1} = (\nabla_y^\iota \la^{-1})_n, \iota=1,2$, \lemref{lem:app-err} and \lemref{lem:mom-v} imply that
\bea\ad
\EE\sup_{t\in [0,T]}|I_2^{\e,n,n'}(t)|^p =\EE\sup_{t\in [0,T]}\bigg|\int_0^t [F_n-F](s,x_s^\e,y_s^\e,v_s^\e)\cdot v_s^\e ds \bigg|^p \\
\aad \leq C_{p,T} \|F_n-F\|_\infty^p\, \EE\int_0^T |v_s^\e|^p ds  \leq C_{p,T}\, n^{-\al p} (1+|v_0|^p).
\eea
For $I_{3}^{\e,n,n'}$, the boundedness of $\sg$ gives
\bea\disp
\EE\sup_{t\in [0,T]}|I_3^{\e,n,n'}|^p \ad = \EE\sup_{t\in [0,T]} \bigg|\int_0^t (\sg^{\la_n} -\sg^\la)(s,x_s^\e, y_s^\e) dW_s \bigg|^p \\
\aad \leq \EE\bigg(\int_0^T |(\sg^{\la_n}-\sg^\la)(s,x_s^\e, y_s^\e)|^2 ds \bigg)^{p/2}\leq C_{p,T,\theta}\, n^{-\al p}.
\eea
For $I_4^{\e,n,n'}$, we have
\beq{I4}\barray\ad
\frac{1}{\e^p}\, \EE\sup_{t\in [0,T]} \bigg|\int_0^t \CL_0 \big[(\Phi_n-\Phi)(s,x_s^\e,y_s^\e,v_s^\e) \big] ds \bigg|^p \\
\aad \leq \frac{C_{p,T}}{\e^p} \EE\int_0^T |\la(s,x_s^\e,y_s^\e)v_s^\e\cdot (\la_n^{-1}(s,x_s^\e,y_s^\e)-\la^{-1}(s,x_s^\e,y_s^\e))|^p ds \\
\aad \leq C_{p,T,\theta} n^{-\al p} \e^{-p}\, \EE\bigg(\sup_{t\in [0,T]}|v_t^\e|^p\bigg) \leq C_{p,T,\theta}(1+|v_0|^p)n^{-\al p}\e^{-p}.
\earray\eeq

By \lemref{thm:Poi}, $\Psi_{n'}$ and $\Psi$ are twice continuously differentiable of $v$. Thus $\nabla_v^\iota (\Psi_{n'}) = (\nabla_v^\iota \Psi)_{n'}, \iota=1,2$. Applying \lemref{lem:app-err} to the function $\nabla_v^\iota \Psi$, we have
\bea\ad
\EE\sup_{t\in [0,T]}|I_5^{\e,n,n'}(t)|^p = \EE\sup_{t\in [0,T]} \bigg|\int_0^t \CL_0 \big[\Psi_{n'}(s,x_s^\e,y_s^\e,v_s^\e)- \Psi(s,x_s^\e,y_s^\e,v_s^\e)\big] ds\bigg|^p \\
\aad \leq C_{p,T} \EE\int_0^T |(-\la(s,x_s^\e,y_s^\e)v_s^\e)\cdot [\nabla_v(\Psi_{n'}-\Psi)](s,x_s^\e,y_s^\e,v_s^\e)|^p \\
\aad \qquad\qquad\quad  + \Big|\half [\sg\sg^\top](s,x_s^\e,y_s^\e)::\nabla_v^2[\Psi_{n'}-\Psi](s,x_s^\e,y_s^\e,v_s^\e) \Big|^p ds \\
\aad \leq C_{p,T}\, (C_0)^p \, (n')^{-\al p}\, \EE\bigg[\sup_{t\in [0,T]}\big(|v_t^\e|^p+|v_t^\e|^{2p}+|v_t^\e|^{3p}\big) \bigg] \\
\aad \leq C_{p,T,\theta}(1+|v_0|^p+|v_0|^{2p}+|v_0|^{3p}) [(n')^{-2\al p}+(n')^{-p}].
\eea
Similarly, since both $\Upsilon$ and $\Upsilon_{n'}$ are twice continuously differentiable to $v$, we obtain
\bea\ad
\EE\sup_{t\in [0,T]}|I_6^{\e,n,n'}|^p = \EE\sup_{t \in [0,T]}\bigg| \int_0^t \CL_0\big[\Upsilon_{n'}(s,x_s^\e, y_s^\e,v_s^\e)- \Upsilon(s,x_s^\e,y_s^\e,v_s^\e)\big] ds \bigg|^p \\
\aad \leq C_{p,T} (C_0)^p\, {(n')}^{-\al p}\, \EE\sup_{t\in [0,T]} \Big(|v_t^\e|^p+|v_t^\e|^{2p}\Big) \\
\aad \leq C_{p,T,\theta} (1+|v_0|^p+|v_0|^{2p}) [(n')^{-2\al p}+(n')^{-p}].
\eea
For $I_7^{\e,n,n'}$, by \lemref{lem:app-err}, we have
\bea\ad\!\!\!\!\!\!\!
\EE\sup_{t\in [0,T]}|I_6^{\e,n,n'}(t)|^p \\
\aad\!\!\!\!\!\!\! =\EE\sup_{t\in [0,T]} \bigg|  \int_0^t \e\, \partial_s \Phi_n(s,x_s^\e,y_s^\e,v_s^\e) + \e^2 \partial_s [\Psi_{n'}+\Upsilon_{n'}](x,x_s^\e,y_s^\e,v_s^\e)ds \bigg|^p \\
\aad\!\!\!\!\!\!\! \leq C_{p,T,\theta} \, \EE\int_0^T\! \Big| \e\, n^{1-\al}(1+|v_t^\e|) + \e^2\, (n')^{2-2\al}(1+|v_t^\e|^2) + \e^2\,(n')^{2-2\al} (1+|v_t^\e|)  \Big|^p ds  \\
\aad\!\!\!\!\!\!\! \leq C_{p,T,\theta} (\e n^{1-\al})^p\, \, \EE\bigg[\sup_{t\in [0,T]}(1+|v_t^\e|^p)\bigg]\\
\aad\!\!\!\!\!\!\!\quad + C_{p,T,\theta} |\e (n')^{2-2\al}|^p \EE\bigg[\sup_{t\in [0,T]}
\big(1+|v_t^\e|^{p}+ |v_t^\e|^{2p} \big)\bigg] \\
\aad\!\!\!\!\!\!\! \leq C_{p,T,\theta}(1+|v_0|^p+|v_0|^{2p})\big[|\e n^{1-\al}|^p+ |\e (n')^{2-2\al}|^p\big].
\eea

Take $n=\e^{-\beta_1}$ and $n'=\e^{-\beta_2}$ for some $\beta_1,\beta_2>0$. Then to make $\e\, n^{1-\al} = \e^{1-(1-\al)\beta_1}$ go to zero, we require $\beta_1<1/(1-\al)$. Moreover, to make \eqref{I4} converge to zero, we require $n^{-\al}\e^{-1}=\e^{\al \beta_1-1} \to 0$, thus $\beta_1>1/\al$. For any $\al\in (1/2,1)$, there exists a $\beta_1>0$ such that 
$1/\al <\beta_1 <1/(1-\al)$. To deal with $I_8^{\e,n,n'}$, \eqref{v-sys} yields that
\bea\ad
|x_s^\e| \leq |x_0|+ \frac{1}{\e} \bigg|\int_0^s v_r^\e dr \bigg| \leq |x_0|+ \frac{T}{\e} \sup_{r\leq s}|v_r^\e|,
\eea
which implies
\beq{est-ex}
\e |x_s^\e| \leq \e|x_0| + T\, \sup_{r\leq s} |v_r^\e|.
\eeq
By \lemref{lem:app-err} and \eqref{est-ex}, we have
\begingroup
\allowdisplaybreaks
\begin{align}
&
\EE\sup_{t\in [0,T]}|I_8^{\e,n,n'}(t)|^p \notag\\
&  = \EE\sup_{t\in [0,T]} \bigg|\int_0^t \e\, \Big\{\CL_1[\Psi_{n'}+\Upsilon_{n'}](s,x_s^\e,y_s^\e,v_s^\e)+ \CL_2 [\Psi_{n'}+\Upsilon_{n'}](s,x_s^\e,y_s^\e,v_s^\e)\Big\} ds \bigg|^p \notag\\
&  =\EE\sup_{t\in [0,T]} \bigg|\int_0^t \e\,\bigg\{ v_s^\e \cdot \nabla_x \Psi_{n'}(s,x_s^\e,y_s^\e,v_s^\e)+ b(s,x_s^\e,y_s^\e) \cdot \nabla_v \Psi_{n'}(s,x_s^\e,y_s^\e,v_s^\e)\notag\\
& \quad + v_s^\e \cdot \nabla_x \Upsilon_{n'}(s,x_s^\e,y_s^\e,v_s^\e) + b(s,x_s^\e,y_s^\e) \cdot \nabla_v \Upsilon_{n'}(s,x_s^\e,y_s^\e,v_s^\e) \notag\\
& \quad + f(s,x_s^\e,y_s^\e) \cdot \nabla_y \Psi_{n'}(s,x_s^\e,y_s^\e,v_s^\e)+\half (gg^\top)(s,x_s^\e,y_s^\e):: \nabla_y^2 \Psi_{n'}(s,x_s^\e,y_s^\e,v_s^\e) \notag\\
& \quad + f(s,x_s^\e,y_s^\e)\cdot \nabla_y \Upsilon_{n'}(s,x_s^\e, y_s^\e, v_s^\e) + \half (gg^\top)(s,x_s^\e,y_s^\e)::\nabla_y^2 \Upsilon_{n'}(s,x_s^\e, y_s^\e,v_s^\e) \bigg\} ds \bigg|^p \notag\\
&  \leq C_{p,T}\, \EE\int_0^T \e^p\, \Big[|v_s^\e| (1+|v_s^\e|^2 ) + (1+|x_s^\e|)(1+|v_s^\e|^2) \notag\\
& \qquad\qquad\qquad\quad
+ |v_s^\e| (1+|v_s^\e|) + (1+|x_s^\e|)(1+|v_s^\e|) \notag\\
& \qquad\qquad\qquad\quad +  (1+|v_s^\e|^2) + (n') \, (1+|v_s^\e|^2)
+ (1+|v_s^\e|) + (n') \, (1+|v_s^\e|) \Big]^p ds \notag\\
&  \leq C_{p,T}\,\EE \int_0^T\!\! \e^p\, \Big\{ \big(1+|v_s^\e|+|v_s^\e|^2+|v_s^\e|^3\big)^p + \Big[\Big(\e|x_0|+T\,\sup_{r\leq s}|v_r^\e|\Big)(1+|v_s^\e|+|v_s^\e|^2) \Big]^p \notag\\
&  \qquad\qquad\qquad\qquad  + (n')^{p}  (1+|v_s^\e|+|v_s^\e|^2)^p
\Big\} ds\notag \\
&  \leq C_{p,T}(1+|x_0|)^p \big[\e^p+|\e (n')|^p\big] \times \EE\bigg[\sup_{t\in [0,T]}\Big(1+|v_t^\e|^{p}+|v_t^\e|^{2p} + |v_t^\e|^{3p}\Big)\bigg] \notag \\
&  \leq C_{p,T,\theta}(1+|x_0|^p)(1+|v_0|^p+|v_0|^{2p}+|v_0|^{3p})\big[\e^p+|\e (n')|^p\big]. \notag
\end{align}
\endgroup
Thus, take $0<\beta_2<[1/(2-2\al)]\wedge 1$, the above inequality converges to zero.

For $I_9^{\e,n,n'}$, the \BDG inequality yields
\bea\ad\!\!\!\!
\EE\sup_{t\in [0,T]}|I_9^{\e,n,n'}(t)|^p =
\EE\sup_{t\in [0,T]} \bigg|\int_0^t \e \nabla_v[\Psi_{n'}+\Upsilon_{n'}](s,x_s^\e,y_s^\e,v_s^\e)\sg(s,x_s^\e,y_s^\e) dW_s \bigg|^p \\
\aad\!\!\!\! \leq \EE\bigg( \int_0^T \big|\e \nabla_v [\Psi_{n'}+\Upsilon_{n'}](s,x_s^\e,y_s^\e,v_s^\e)\sg(s,x_s^\e,y_s^\e) \big|^2 ds \bigg)^{p/2} \\
\aad\!\!\!\! \leq C_{p,T}\, \e^p\, \EE\bigg[\sup_{t\in [0,T]}\big(1+|v_t^\e|^{p}+|v_t^\e|^{2p} \big) \bigg] \leq C_{p,T,\theta}\, \e^p\, (1+|v_0|^p+|v_0|^{2p}).
\eea
Finally, a similar argument analogous to the above yields that
\bea\ad
\EE\sup_{t\in [0,T]}|I_{10}^{\e,n,n'}(t)|^p = \EE\sup_{t\in [0,T]}\bigg| \int_0^t \sqe\, \nabla_y \la_n^{-1}(s,x_s^\e,y_s^\e) g(s,x_s^\e,y_s^\e)v_s^\e \\
\aad\qquad\qquad\quad\qquad\qquad\qquad\qquad  +\e^{3/2} \nabla_y[\Psi_{n'}+\Upsilon_{n'}](s,x_s^\e,y_s^\e,v_s^\e) g(s,x_s^\e,y_s^\e)dB_s \bigg|^p \\
\aad\!\!\!\! \leq C_{p,T}\big[\e^{p/2}+\e^{3p/2} \big]\, \EE\bigg[ \sup_{t\in [0,T]}\Big(1+|v_t^\e|^p+|v_t^\e|^{2p}\Big)\bigg] \\
\aad\!\!\!\! \leq C_{p,T,\theta}\, \big[\e^{p/2}+\e^{3p/2} \big]\,(1+|v_0|^p+|v_0|^{2p}).
\eea

Consequently, combining all above estimates, there exist $\beta_1\in (1/\al,1/(1-\al))$ and $\beta_2\in (0,[1/(2-2\al)]\wedge 1)$ such that for $n=\e^{-\beta_1}, n'=\e^{-\beta_2}$, by the \gronwall inequality, we have
\bea\ad
\EE\bigg[\sup_{t\in [0,T]}|x_t^\e|^p\bigg] \leq C(1+|x_0|^p)(1+|v_0|^p+|v_0|^{2p}+|v_0|^{3p}).
\eea
By an analogous argument with the proof of the first inequality in \eqref{mom-x}, the uniform moment boundedness of $\wdt x^\e$ in \eqref{mom-x} follows.
The proof is then completed.
\end{proof}

\begin{rem}\label{rem:conv-RI}\rm{
    From the computation in \lemref{lem:mom-x}, we obtain
    \bea\ad
    \lim_{\e\to 0} \EE\sup_{t\in [0,T]} \bigg|R_{0,t}^{\e,n,n'}+\sum_{i=1}^{10} I_{i}^{\e,n,n'}(t)\bigg|^p =0.
\eea
It implies that $R_{0,\cdot}^{\e,n,n'}+\sum_{i=1}^{10} I_i^{\e,n,n'}\cd$ converges to zero, uniformly in time.
}

\end{rem}

We proceed to prove the following lemma.

\begin{lem}\label{lem:holder-t}
Let $p \geq 2$. Then there exists a constant $C>0$ such that $\forall\,\e>0$,
\bea
\EE|\wdt x_{t_2}^\e - \wdt x_{t_1}^\e|^p
\leq C(|t_2-t_1|^{p/2} +\e), \
\EE|x_{t_2}^\e-x_{t_1}^\e|^p
\leq C(|t_2-t_1|^{p/2}+\e),
\eea
for every $t_1,t_2\in [0,T]$.
\end{lem}

\begin{proof}
Let $t_1\leq t_2\in [0,T]$, by the definition of $\wdt x_t^\e$ in \eqref{wdt-x}, we have
\bea\!\!\!
\EE|\wdt x_{t_2}^\e - \wdt x_{t_1}^\e|^p \ad\!\!\! \leq 13^{p-1}\, \EE\bigg|\int_{t_1}^{t_2} b^\la(s(\dl_\e), x_{s(\dl_\e)}^\e, \wdt y_s^\e) + M^{\partial \la}(s(\dl_\e), x_{s(\dl_\e)}^\e, \wdt y_s^\e)ds\bigg|^p\\
\aad\!\!\! +13^{p-1}\, \EE\bigg|\int_{t_1}^{t_2} \sg^\la(s(\dl_\e), x_{s(\dl_\e)^\e}, \wdt y_s^\e) dW_s\bigg|^p + 13^{p-1}\, \EE|R_{t_2}^{\e,n,n'}-R_{t_1}^{\e,n,n'}|^p \\
\aad\!\!\! + 13^{p-1} \EE \sum_{i=1}^{10} |I_i^{\e,n,n'}(t_2)-I_{i}^{\e,n,n'}(t_1)|^p\\
\ad\!\!\!=: 13^{p-1}\,(\CO_1 + \CO_2+\CO_3+\CO_4).
\eea
By the \holder and \BDG inequality, we have
\bea\!\!\!
\CO_1+\CO_2 \ad \leq
 |t_2-t_1|^{p-1}\, \EE\int_{t_1}^{t_2} |b^\la(s(\dl_\e),x_{s(\dl_\e)}^\e, \wdt y_s^\e)+M^{\partial \la}(s(\dl_\e), x_{s(\dl_\e)}^\e, \wdt y_s^\e)|^p ds \\
\aad \quad + C_p |t_2-t_1|^{(p-2)/2}\,  \EE\int_{t_1}^{t_2} |\sg^\la(s(\dl_\e), x_{s(\dl_\e)}^\e, \wdt y_s^\e)|^p ds \\
\aad \leq  |t_2-t_1|^{p-1} \EE\int_{t_1}^{t_2} C_p(1+|x_{s(\dl_\e)}^\e|)^p ds  + C_p |t_2-t_1|^{(p-2)/2} |t_2-t_1| \\
\aad \leq C_{p,T}\, |t_2-t_1|^{p/2}.
\eea
An analogous argument applies to $\EE|I_{i}^{\e,n,n'}(t_2)-I_i^{\e,n,n'}(t_1)|^p$ for each $i=1,\dots, 10$, remembering the choice of $\beta_1,\beta_2>0$, we obtain that
$\CO_4\leq C\,|t_2-t_1|^{p/2}.$
It remains to estimate $\EE|R_{0,t_2}^{\e,n,n'}-R_{0,t_1}^{\e,n,n'}|^p$. From the definition of $R_{0,t}^{\e,n,n'}$ in \eqref{Rt} and the estimate \eqref{EE-Rt}, we have
$\CO_3=
\EE|R_{0,t_2}^{\e,n,n'}-R_{0,t_1}^{\e,n,n'}|^p \leq C_p \, \EE\sup_{t\in[0,T]}|R_{0,t}^{\e,n,n'}|^p \leq C \,\e.$
Consequently, it yields that
$\EE|\wdt x_{t_2}^\e- \wdt x_{t_1}^\e|^p \leq C(|t_2-t_1|^{p/2}+\e).$
An analogous argument applies to $x_{t_2}^\e-x_{t_1}^\e$ completes the proof.
\end{proof}

\begin{cor}
Suppose 
\assmref{ass:gd-lip} hold. Then
\bea\ad
\lim_{\e\to 0}\sup_{t\in [0,T]}\EE|y_t^\e-\wdt y_t^\e|^2=0.
\eea
\end{cor}

\begin{proof}
The proof can be found in \cite[pp. 417--418]{Feo21}, thus the details are omitted.
\end{proof}

\begin{lem}\label{lem:diff-x-xtil}
We have
\bea\ad
\lim_{\e\to 0} \EE\bigg[\sup_{t\in [0,T]}|x_t^\e -\wdt x_t^\e| \bigg] =0.
\eea
\end{lem}

\begin{proof}
From the definition of $\wdt x^\e$ in \eqref{wdt-x}, we obtain
\bea\ad
\EE\bigg[\sup_{t\in [0,T]}|x_{t}^\e - \wdt x_t^\e|^2\bigg]\\
\aad \leq \EE\sup_{t\in [0,T]}\bigg|\sum_{k=0}^{\lfloor t/\dl_\e \rfloor+1} \int_{k\dl_\e}^{[k+1]\dl_\e \wedge t} b^\la(k\dl_\e, x_{k\dl_\e}^\e, \wdt y_s^\e) - b(s,x_s^\e,y_s^\e) ds \bigg| \\
\aad\quad + \EE\sup_{t\in [0,T]} \bigg|\sum_{k=0}^{\lfloor t/\dl_\e \rfloor+1} \int_{k\dl_\e}^{[k+1]\dl_\e \wedge t} M^{\partial \la} (k\dl_\e,x_{k\dl_\e}^\e,\wdt y_s^\e) -M^{\partial \la}(s,x_s^\e,y_s^\e) ds \bigg|  \\
\aad\quad + \EE\sup_{t\in [0,T]} \bigg| \sum_{k=0}^{\lfloor t/\dl_\e \rfloor+1} \int_{k\dl_\e}^{[(k+1)\dl_\e] \wedge t} \sg^\la(k\dl_\e, x_{k\dl_\e}^\e, \wdt y_s^\e) - \sg^\la(s,x_s^\e,y_s^\e) dW_s \bigg| \\
\aad =: \CE_1^\e+ \CE_2^\e + \CE_3^\e.
\eea
For $\CE_1^\e$, the local Lipschitz of $b^\la$ in \remref{rem:growth} and the \holder inequality imply that
\bea
\CE_1^\e \ad \leq T\, \EE \sum_{k=0}^{\lfloor T/\dl_\e \rfloor+1} \int_{k\dl_\e}^{[k+1]\dl_\e \wedge T} |b^\la(k\dl_\e, x_{k\dl_\e}^\e, y_s^\e)- b^\la(s,x_s^\e, y_s^\e)| ds \\
\aad \leq C_T \sum_{k=0}^{\lfloor T/\dl_\e \rfloor+1} \int_{k\dl_\e}^{[k+1]\dl_\e \wedge T} \EE \Big\{ \big(1+|x_s^\e|+|x_{k\dl_\e}^\e| \big) \\
\aad \qquad \qquad\qquad\qquad \qquad \quad \times \big[(s-k\dl_\e)^{\al} + |x_s^\e - x_{k\dl_\e}^\e|  + |y_s^\e - \wdt y_s^\e| \big] \Big\} ds  \\
\aad \leq C_T \sum_{k=0}^{\lfloor T/\dl_\e \rfloor +1} \int_{k\dl_\e}^{[(k+1)\dl_\e]\wedge T} \Big\{\EE \big(1+|x_s^\e|+|x_{k\dl_\e}^\e|\big)^2\Big\}^{1/2} \\
\aad \qquad \qquad\qquad\qquad \qquad \quad \times \Big\{(s-k\dl_\e)^{2\al} + \EE|x_s^\e-x_{k\dl_\e}^\e|^2 + \EE|y_s^\e-\wdt y_s^\e|^2\Big\}^{1/2}ds  \\
\aad \leq C_T \bigg\{\sum_{k=0}^{\lfloor T/\dl_\e \rfloor+1} \int_{k\dl_\e}^{[(k+1)\dl_\e]\wedge T} \EE \big(1+|x_s^\e|+ |x_{k\dl_\e}^\e| \big)^2 \bigg\}^{1/2} \\
\aad \qquad \times \bigg\{\sum_{k=0}^{\lfloor T/\dl_\e \rfloor+1} \int_{k\dl_\e}^{[(k+1)\dl_\e] \wedge T} (s-k\dl_\e)^{2\al} + \EE|x_s^\e - x_{k\dl_\e}^\e |^2 + \EE|y_s^\e -\wdt y_s^\e|^2  \bigg\}^{1/2} .
\eea

By \lemref{lem:mom-x}, \lemref{lem:holder-t}, and \lemref{lem:mom-y}, we have $\CE_1^\e\to 0$ as $\e\to 0$. Analogously, we can compute that $\CE_2^\e \to 0$ as $\e\to 0$. For the $\CE_3^\e$, by the \BDG inequality and Jensen's inequality, we have
\bea
\CE_3^\e \ad \leq C_T\, \EE\bigg( \sum_{k=0}^{\lfloor T/\dl_\e \rfloor} \int_{k\dl_\e}^{[(k+1)\dl_\e]\wedge T} \big| \sg^\la(k\dl_\e, x_{k\dl_\e}^\e, \wdt y_s^\e) - \sg^\la(s,x_s^\e,y_s^\e) \big|^2 ds \bigg)^{1/2} \\
\aad \leq C_T\, \bigg(\sum_{k=0}^{\lfloor T/\dl_\e \rfloor} \int_{k\dl_\e}^{[(k+1)\dl_\e]\wedge T} (s-k\dl_\e)^{2\al} + \EE |x_s^\e - x_{k\dl_\e}^\e|^2 + \EE |y_s^\e - \wdt y_s^\e|^2  ds\bigg)^{1/2},
\eea
from which it follows that $\CE_{3}^\e \to 0$, as $\e\to 0$. This completes the proof of the lemma.
\end{proof}

Recall \eqref{wdt-x}, let us define $
\bar x_t^\e:=\wdt x_t^\e -R_{0,t}^{\e,n,n'}-\sum_{i=1}^{10} I_i^{\e,n,n'}(t)$. That is,
\bea
\bar x_t^\e \ad := x_0+ \int_0^t b^{\la}(s(\dl_\e), x_{s(\dl_\e)}^\e, \wdt y_s^\e)+M^{\partial \la}(s(\dl_\e), x_{s(\dl_\e)}^\e,\wdt y_s^\e) ds \\
\aad\quad + \int_0^t \sg^\la(s(\dl_\e),x_{s(\dl_\e)}^\e,\wdt y_s^\e) dW_s.
\eea

In view of Remark \ref{rem:conv-RI}, the term $R_{0,\cdot}^{\e,n,n'} + \sum_{i=1}^{10} I_i^{\e,n,n'}(\cdot)$ converges weakly to the zero process. Following Kushner \cite[Lemma 5, p. 50]{Kus84}, to characterize the limiting dynamics of $\wdt{x}^\e$, it suffices to establish that $\bar{x}^\e$ converges weakly to $\bar{x}$.
By Lemma \ref{lem:holder-t} and Lemma \ref{lem:mom-x}, the family $\{\wdt x^\e\}_{\e>0}$ is tight, which implies the tightness of $\{\bar x^\e\}_{\e>0}$ as well. According to Prohorov's theorem, we can extract a subsequence (still denoted by $\{\bar x^\e\}_{\e>0}$ for simplicity) that converges weakly to some limit $\bar x$. By the Skorokhod representation theorem, we may assume, without loss of generality, that $\bar x^\e$ converges to $\bar x$ almost surely as $\e \to 0$, uniformly on any bounded time interval.

To proceed, we characterize $\bar x$ as a unique solution to the martingale problem associated with $\{\bar \CL_t\}_{t\geq 0}$, where $\bar \CL_t$ is defined by
\bea
\bar \CL_t \phi(x)\ad = \sum_{i=1}^{d_1} \Big[\bar b^\la_i(t,x)+ \bar M^{\partial \la}_i(t,x) \Big] \frac{\partial \phi(x)}{\partial x_i} +\half \sum_{i,k=1}^{d_1} \bar a^\la_{ik}(t,x) \frac{\partial^2 \phi(x)}{\partial x_i \partial x_k}.
\eea

\subsection{Proof of the main result}
\begin{prop}\label{prop:mart}
For every $\phi\in C_b^2(\rr^{d_1})$, the process
\bea\ad
\bar N_t^{\e,\phi}:= \phi(\bar  x_t^\e)-\phi(x_0)-\int_0^t \CL_s^\e\, \phi(\bar x_s^\e)ds,
\eea
is a martingale, where $\CL_s^\e$ is defined by
\bea
\CL_s^\e \phi(x)\ad :=\nabla \phi(x) \cdot \big[ b^\la(s(\dl_\e), x_{s(\dl_\e)}^\e, \wdt y_s^\e)+ M^{\partial \la}(s(\dl_\e), x_{s(\dl_\e)}^\e, \wdt y_s^\e)\big]\\
\aad\quad  + \half \Tr\Big[a^{\la}(s(\dl_\e),x_{s(\dl_\e)}^\e, \wdt y_s^\e) \nabla_x^2 \phi(x)\Big].
\eea
\end{prop}

\begin{proof}
Since $\bar x^\e$ is an $\rr^{d_1}$-valued continuous semimartingale, It\^{o}'s formula yields
\bea
\phi(\bar x_t^\e)\ad =\phi(x_0)+ \int_0^t \nabla\phi(\bar x_s^\e) \cdot \big[b^\la(s(\dl_\e), x_{s(\dl_\e)}^\e, \wdt y_s^\e) + M^{\partial \la}(s(\dl_\e), x_{s(\dl_\e)}^\e, \wdt y_s^\e)\big] ds \\
\aad \quad + \int_0^t \nabla \phi(\bar x_s^\e) \cdot \sg^\la(s({\dl_\e}), x_{s(\dl_\e)}^\e, \wdt y_s^\e) dW_s \\
\aad \quad +\half \int_0^t \Tr\Big[a^\la(s(\dl_\e), x_{s(\dl_\e)}^\e, \wdt y_s^\e) \nabla_x^2 \phi(\bar x_s^\e)\Big] ds.
\eea
By \lemref{lem:mom-x} and \lemref{lem:mom-y},  $\bar N_t^{\e,\phi}$ is a martingale.
\end{proof}

\begin{prop}\label{prop:conv-cond}
For every $\phi\in C_b^2(\rr^{d_1})$ and $0<t\leq t+s\leq T$, we have
\bea\ad
\lim_{\e\to 0} \EE\,\bigg| \int_{t_1}^{t_2} \EE\big[\CL_s^\e \phi(\bar x_s^\e) - \bar\CL_s \phi(\bar x_s^\e) \,\big|\, \CF_{t_1 } \big] ds \bigg|=0.
\eea
\end{prop}

\begin{proof}
By the definition of $\CL_s^\e$ and $\bar \CL_s$, we have
$\CL_s^\e \phi(\bar x_s^\e)- \CL_s \phi(\bar x_s^\e) =: J_1^\e +J_2^\e,$
where
\bea
J_1^\e \ad := \nabla \phi(\bar x_s^\e) \cdot \Big[\big(b^\la(s(\dl_\e), x_{s(\dl_\e)}^\e, \wdt y_s^\e)  + M^{\partial\la} (s(\dl_\e), x_{s(\dl_\e)}^\e, \wdt y_s^\e)\big) \\
\aad\qquad\qquad\qquad - \big(\bar b^\la(s, \bar x_s^\e) + \bar{M}^{\partial \la}(s,\bar x_s^\e) \big)\Big] \\
J_2^\e\ad:= \half\Tr\Big[\big(a^\la(s(\dl_\e), x_{s(\dl_\e)}^\e, \wdt y_s^\e)-\bar a^\la(s,\bar x_s^\e) \big) \nabla_x^2 \phi(\bar x_s^\e)\Big].
\eea
It is sufficient to prove for each $i=1,2$,
\beq{E-Ji}
\lim_{\e \to 0} \EE\left| \int_{t_1}^{t_2} \EE\big[ J_i^\e \,|\, \CF_{t_1} \big] ds \right| =0.
\eeq
For $J_1^\e$, it can be decomposed as $J_1^\e=J_{1,1}^\e +J_{1,2}^\e + J_{1,3}^\e$, where
\bea
J_{1,1}^\e \ad\!\!\! := \Big(\nabla \phi(\bar x_s^\e)-\nabla \phi\big(x_{s(\dl_\e)}^\e\big) \Big) \Big[b^\la\big(s(\dl_\e), x_{s(\dl_\e)}^\e, \wdt y_s^\e \big) + M^{\partial \la}\big(s(\dl_\e), x_{s(\dl_\e)}^\e, \wdt y_s^\e \big) \\
\aad \qquad \qquad \qquad\qquad \qquad\qquad - \big(\bar b^\la(s,\bar x_s^\e)+ \bar M^{\partial \la}(s,\bar x_s^\e) \big) \Big],\\
J_{1,2}^\e \ad\!\!\! := \nabla \phi\big(x_{s(\dl_\e)}^\e \big) \Big[b^\la \big(s(\dl_\e),x_{s(\dl_\e)}^\e, \wdt y_s^\e\big)+M^{\partial \la}\big(s(\dl_\e), x_{s(\dl_\e)}^\e, \wdt y_s^\e\big) \\
\aad \qquad \qquad\qquad - \big(\bar b^\la(s(\dl_\e),x_{s(\dl_\e)}^\e) + \bar M^{\partial \la}(s(\dl_\e), x_{s(\dl_\e)}^\e \big) \Big], \\
J_{1,3}^\e \ad\!\!\!:= \nabla \phi \big(x_{s(\dl_\e)}^\e \big) \Big[ \bar b^\la(s(\dl_\e), x_{s(\dl_\e)}^\e)+\bar M^{\partial \la}\big(s(\dl_\e), x_{s(\dl_\e)}^\e \big) - \bar b^\la(s,\bar x_s^\e) -\bar M^{\partial \la}(s,\bar x_s^\e) \Big].
\eea

The growth condition, together with the local regularity of $b^\la$ in \remref{rem:growth} and the regularity of $M^{\partial \la}$ (both being Lipschitz in $x,y$ and
\holder in $t$), yields that
\newline
$|J_{1,2}^\e|+|J_{1,3}^\e|\leq C \big(1+|x_{s(\dl_\e)}^\e|+|\bar x_s^\e|\big) \big(|s-s(\dl_\e)|^\al+ |x_{s(\dl_\e)}^\e- \bar x_s^\e| \big).$
Consequently,
\bea\ad
\Big(\EE \int_{t_1}^{t_2} |J_{1,1}^\e(s)|+ |J_{1,3}^\e(s)| ds \Big)^2 \\
\aad \leq C \bigg(\int_{t_1}^{t_2} |s-s(\dl_\e)|^{2\al} + \EE \big|x_{s(\dl_\e)}^\e - \bar x_s^\e \big|^2 ds \bigg) \bigg(\int_{t_1}^{t_2} \big(1+ \EE |x_{s(\dl_\e)}^\e|^2 + \EE |\bar x_s^\e|^2 \big) ds \bigg).
\eea
By \lemref{lem:mom-x}, \lemref{lem:holder-t} and \lemref{lem:diff-x-xtil}, we conclude that
\beq{E-I13}
\lim_{\e\to 0} \EE \int_{t_1}^{t_2} \big(|J_{1,1}^\e(s) + J_{1,3}^\e(s)| \big) ds =0.
\eeq
Let us now estimate $J_{1,2}^\e$. We have
\bea\ad\!\!\!
\int_{t_1}^{t_2} \EE\big[J_{1,2}^\e(s) \,|\, \CF_{t_1}\big] ds =\sum_{k=[t_1/\dl_\e]+1}^{\lfloor t_2/\dl_\e \rfloor-1} \int_{k\dl_\e}^{(k+1) \dl_\e} \EE\big[\EE\big(J_{1,2}^\e(s)\,|\, \CF_{k\dl_\e}\big)\,|\, \CF_{t_1}\big] ds \\
\aad\quad +\int_{t_1}^{([t_1/\dl_\e]+1)\dl_\e} \EE\big[J_{1,2}^\e(s) \,|\, \CF_{t_1}\big]\, ds +\int_{\lfloor t_2/\dl_\e \rfloor\dl_\e}^{t_2} \EE\big[\EE\big(J_{1,2}^\e(s) \,|\, \CF_{\lfloor t_2/\dl_\e \rfloor\dl_\e}\big)  \,|\, \CF_{t_1}\big] ds.
\eea
We note that
the distribution of the process
$y_{1,\e}(s):=\wdt y^\e(k\dl_\e+s),\quad s\in [0,\dl_\e]$
coincides with that of
$y_{2,\e}(s):=y^{k\dl_\e, x_{k\dl_\e}^\e, y_{k\dl_\e}^\e}(s/\e), \quad s\in [0,\dl_\e],$
where $y^{k\dl_\e, x_{k\dl_\e}^\e, y_{k\dl_\e}^\e}$ is the solution of the process \eqref{frozen} with random frozen slow variable $x_{k\dl_\e}^\e$, random initial
data
$y_{k\dl_\e}^\e$ at initial time $k\dl_\e$. Then for any $k=\lfloor t_1/\dl_\e\rfloor,\dots,\lfloor t_2/\dl_\e\rfloor -1$,
we have
\bea
\ad
\int_{k\dl_\e}^{(k+1)\dl_\e} \!\!\EE\big[J_{1,2}^\e(s) \,|\, \CF_{k\dl_\e}\big] ds \\
\aad
= \int_0^{\dl_\e} \EE\Big\{\nabla\phi(x_{k\dl_\e}^\e)\Big[b^\la(k\dl_\e, x_{k\dl_\e}^\e, y_{1,s}^\e) + M^{\partial \la} (k \dl_\e, x_{k\dl_\e}^\e, y_{1,s}^\e) \\
\aad \qquad \qquad\qquad\qquad\quad  - \bar b^{\la}(k\dl_\e, x_{k\dl_\e}^\e)  -\bar M^{\partial\la}(k\dl_\e, x_{k\dl_\e}^\e)\Big] \,\Big|\, \CF_{k\dl_\e}\Big\} ds  \\
\aad
 =  \int_0^{\dl_\e} \EE\Big\{\nabla\phi(x_{k\dl_\e}^\e)\Big[b^\la(k\dl_\e, x_{k\dl_\e}^\e, y_{2,s}^\e) + M^{\partial \la} (k \dl_\e, x_{k\dl_\e}^\e, y_{2,s}^\e) \\
\aad \qquad \qquad\qquad\qquad\quad  - \bar b^{\la}(k\dl_\e, x_{k\dl_\e}^\e)  -\bar M^{\partial\la}(k\dl_\e, x_{k\dl_\e}^\e)\Big] \,\Big|\, \CF_{k\dl_\e}\Big\} ds.
\eea
By change of variables
and the Markov property, we obtain
\bea\ad
\int_{k\dl_\e}^{(k+1)\dl_\e} \EE\big[J_{1,2}^\e(s) \,|\, \CF_{k\dl_\e}\big] ds \\
\aad = \e\int_{0}^{\dl_\e/\e} \EE\Big\{ \nabla\phi(x_{k \dl_\e}^\e) \Big[b^\la(k\dl_\e, x_{k\dl_\e}^\e, y^{k\dl_\e, x_{k\dl_\e}^\e, y_{k\dl_\e}^\e}_s+ M^{\partial \la}(k\dl_\e, x_{k\dl_\e}, y_s^{k\dl_\e,x_{k\dl_\e}^\e, y_{k\dl_\e}^\e} ) \\
\aad \qquad \qquad \qquad\qquad\qquad - \bar b^{\la}(k\dl_\e, x_{k\dl_\e}^\e)  -\bar M^{\partial\la}(k\dl_\e, x_{k\dl_\e}^\e)\Big] \, \Big|\, \CF_{k\dl_\e} \Big\} ds \\
\aad = \e \int_0^{\dl_\e/\e}\EE\Big\{\nabla \phi(x_{k\dl_\e}^\e) \Big[b^\la(k\dl_\e, x, y_s^{k\dl_\e,x,y}) +M^{\partial \la}(k\dl_\e, x, y_s^{k\dl_\e,x,y})\\
\aad\qquad \qquad \qquad \qquad \qquad - \bar b^{\la}(k\dl_\e,x) - \bar M^{\partial \la}(k\dl_\e, x) \Big]_{x=x_{k\dl_\e}^\e,y=y_{k\dl_\e}^\e }  \,\Big|\, \CF_{k\dl_\e} \Big\} ds.
\eea
Therefore, \lemref{lem:avg-y} implies
\bea\ad
\bigg| \int_{k\dl_\e}^{(k+1)\dl_\e} \EE\big[J_{1,2}^\e(s)\,|\, \CF_{k\dl_\e} \big] ds \bigg| \leq C \dl_\e K(\dl_\e/\e) \big(1+|x_{k\dl_\e}^\e|^2 +|y_{k\dl_\e}^\e|^2 \big).
\eea
Analogously, we have
\bea\ad
\bigg|\int_{t_1}^{([t_1/\dl_\e]+1)\dl_\e} \EE\big[J_{1,2}^\e(s) \,\big| \, \CF_{t_1} \big]  ds \bigg| \\
\aad \leq C \dl_\e \big(1-\{t_1/\dl_\e\}\big) K\big((1-\{t_1/\dl_\e\} ) \dl_\e/\e \big) (1+|x_{t_1}^\e|^2 + |y_{t_1}^\e|^2 ),
\eea
and
\bea\ad\bigg|
\int_{\lfloor t_2/\dl_\e \rfloor\dl_\e}^{t_2} \EE\big[J_{1,2}^\e(s) \,\big|\, \CF_{\lfloor t_2/\dl_\e \rfloor\dl_\e} \big] ds \bigg| \\
\aad \leq C \dl_\e \{t_2/\dl_\e\} K(\{t_2/\dl_\e\}\dl_\e /\e) \big(1+|x_{[t_2 /\dl_\e]\dl_\e}|^2 + |y_{\lfloor t_2/\dl_\e \rfloor\dl_\e}|^2 \big).
\eea
Then \lemref{lem:mom-x} and \lemref{lem:mom-y} leads to
$\lim_{\e\to 0} \EE\big|\int_{t_1}^{t_2} \EE\big[J_{1,2}^\e(s) \,\big|\, \CF_{t_1} \big]  ds \big| =0.$ This, together with
\eqref{E-I13}
yields \eqref{E-Ji}
for $i=1$. Similarly,
$\EE
|\int_{t_1}^{t_2} \EE
[J_2^\e (s) \,\big|\,\CF_{t_1}
]  ds \big|\to 0$ as  $\e\to 0$.
The proof is completed.
\end{proof}

Finally, we prove our main theorem.

\begin{proof}[Proof of \thmref{thm:SK-avg}]
For each $t>0$ and $s>0$, each positive integer $\kappa$, each $0\leq t_i \leq t $ with $i\leq \kappa$, each bounded and continuous function $\rho\cd$, and each twice continuously differentiable function with compact support $\phi\in C_0^2$, to characterize $\bar x$ as the solution of the  martingale problem with generator $\bar \CL$, it suffices to show the following equation holds:
\beq{barx-mart}
\EE\,\rho(\bar x_{t_i}; i\leq \kappa)\bigg[\phi(\bar x_{t+s})- \phi(\bar x_t) -\int_t^{t+s} \bar \CL_s  \phi(\bar x_s) ds \bigg]=0.
\eeq
From \propref{prop:mart}, we have
\bea
0\ad = \EE\,\rho(\bar x_{t_i}^\e; i\leq \kappa) \Big[\phi(\bar x_{t+s}^\e)-\phi(\bar x_t^\e) -\int_t^{t+s} \CL_r^\e \phi(\bar x_r^\e) dr \Big] \\
\ad = \EE\,\rho(\bar x_{t_i}^\e; i \leq \kappa) \Big[\phi(\bar x_{t+s}^\e) - \phi(\bar x_t^\e) - \int_t^{t+s} \bar\CL_r \phi(\bar x_r^\e)dr \Big] \\
\aad\quad + \EE\,\rho(\bar x_{t_i}^\e; i\leq \kappa) \Big[\int_t^{t+s} \bar \CL_r \phi(\bar x_r^\e)- \CL_r^\e \phi(\bar x_r^\e)\, dr \Big].
\eea

By virtue
of the weak convergence, the Skorokhod representation, and the continuity of $\phi$, we have
\bea\ad
\lim_{\e\to 0} \EE\, \rho(\bar x_{t_i}^\e; i\leq \kappa) \Big[\phi(\bar x_{t+s}^\e)- \phi(\bar x_t^\e) -\int_t^{t+s} \bar \CL_r \phi(\bar x_r^\e)\, dr \Big] \\
\aad = \EE\rho(\bar x_{t_i}; i\leq \kappa) \Big[ \phi(\bar x_{t+s}) - \phi(\bar x_t)  -\int_t^{t+s} \bar \CL_r \phi(\bar x_r) \, dr \Big].
\eea
Moreover, we note that
\bea\ad
\bigg| \EE\, \rho(\bar x_{t_i}^\e; i\leq \kappa) \Big[ \int_t^{t+s} \CL_r^\e \phi(\bar x_r^\e) - \bar \CL_r \phi(\bar x_r^\e) dr\Big] \bigg| \\
\aad = \bigg| \EE\rho(\bar x_{t_i}^\e; i\leq \kappa) \int_t^{t+s} \EE\big[ \CL_r^\e \phi(\bar x_r^\e)-\bar\CL_r \phi(\bar x_r^\e) \,\big|\, \CF_t \big] dr \bigg| \\
\aad \leq \|\rho\|_\infty\, \EE\Big|\int_t^{t+s} \EE\big[ \CL_r^\e \phi(\bar x_r^\e) - \bar \CL_r \phi(\bar x_r^\e) \,\big|\,  \CF_t\big]  dr \Big|.
\eea
Therefore, \propref{prop:conv-cond} implies
$\EE\,\rho(\bar x_{t_i}^\e; i \leq \kappa) \Big[\int_t^{t+s} \CL_r^\e\, \phi(\bar x_r^\e) -\bar \CL_r\, \phi(\bar x_r^\e)dr \Big]\to 0$
as $\e\to 0$.
Consequently, \eqref{barx-mart} follows. The proof is completed.
\end{proof}

\section{Numerical Experiment}\label{sec:num}
\begin{figure}[h]
    \begin{minipage}[b]{0.49\textwidth}
        \centering
        \includegraphics[width=\textwidth]{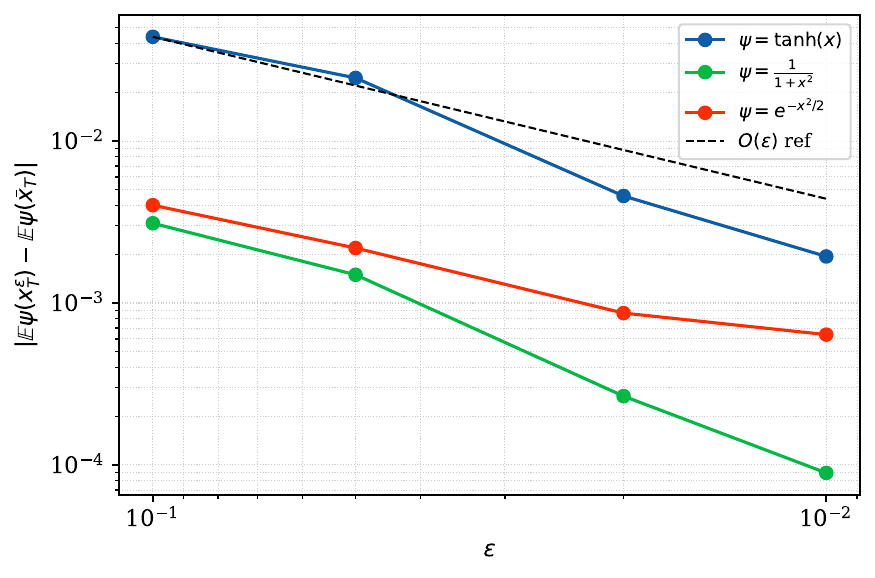}
        \caption{
        Errors estimate.}
        \label{fig:weak-error}
    \end{minipage}
    \hfill
    \begin{minipage}[b]{0.49\textwidth}
        \centering
        \includegraphics[width=\textwidth]{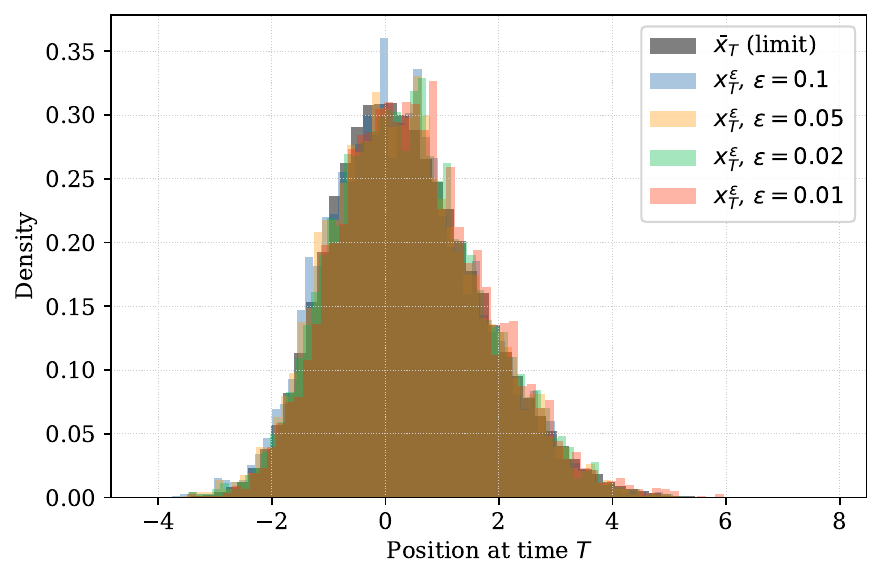}
        \caption{Terminal distributions.}
        \label{fig:weak-hist}
    \end{minipage}
\end{figure}

Let us return to the
numerical demonstration
example \eqref{Bp} and \eqref{env} in \secref{sec:motivation}
with
\bea\left\{\barray\disp
\e^2 \ddot{x}_t^\e = \Big[- x_t^\e -\frac{\kappa_B (\TT_0+\tanh(y_t^\e))}{D_0+\tanh(x_t^\e)} \dot{x}_t^\e \Big] dt + \frac{\sqrt{2}\kappa_B (\TT_0+\tanh(y_t^\e))}{\sqrt{D_0+\tanh(x_t^\e)}}\dot{W}_t \\
\disp dy_t^\e = \frac{1}{\e} \big[\tanh(x_t^\e)-\tanh(y_t^\e)\big]dt + \frac{1}{\sqrt{\e}}dB_t,
\earray\right.\eea
with $x_0^\e=\dot{x}_0^\e=y_0=0$. For simplicity, we take the Boltzmann constant $\kappa_B=1.0$, $\TT_0=2.0$, and $D_0=2.0$. By \thmref{thm:SK-avg}, $x_t^\e$ converges weakly to the $\bar x$ given by
\bea\disp
d\bar x_t = \Big[\frac{-\bar x_t (D_0+\tanh(\bar x_t))}{\kappa_B}\lbar{\TT^{-1}}(\bar x_t)+\nabla_x \tanh(\bar x_t)\Big]dt + \sqrt{2(D_0+\tanh(\bar x_t))} dW'_t,
\eea
with $\bar x_0=0$ and $\lbar{\TT^{-1}}$ is defined by $
\lbar{\TT^{-1}}(x):=\int_\rr (\TT_0+ \tanh(y))^{-1}\mu^{x}(dy)$,
and $\mu^x(dy)$ is the invariant measure of the following
equation
\bea
dy_t = [\tanh(x)-\tanh(y_t)]dt+ dB_t,\quad y_0=0.
\eea
For each fixed $x$, this frozen equation admits an explicit invariant density
\bea\ad
\mu^x(dy)= \frac{\sin(\pi \tanh(x))}{2\pi \tanh(x)}  \frac{e^{2\tanh(x)y}}{\cosh^2(y)}dy,\quad Z(0)=2.
\eea
We use the Euler-Maruyama scheme to simulate the $x^\e$ and $\bar x$. From the weak convergence, we know that for all bounded and continuous functions $\psi\in C_b(\rr^{d_1})$, we have
$|\EE\psi(x_t^\e)-\EE \psi(\bar x_t)| \to 0,\; \forall\, t\in [0,T].$
For the numerical demonstration, we set the terminal time
as $T=1.0$. We evaluate the weak convergence by computing the absolute error $|\mathbb{E}[\psi(x_T^\epsilon)] - \mathbb{E}[\psi(\bar{x}_T)]|$ for $\e \in \{0.1, 0.05, 0.02, 0.01\}$. The test functions used are $\psi(x) \in \{\tanh(x), (1+x^2)^{-1}, e^{-x^2/2}\}$, with expectations estimated using $N_\omega = 20,000$ Monte Carlo samples. The resulting errors are detailed in Table~\ref{tab:weak_conv} and displayed
in Figure~\ref{fig:weak-error}. Additionally, Figure~\ref{fig:weak-hist} displays the terminal distribution histograms generated with $N_\omega = 5,000$ samples.
\begin{table}[h]
\centering
\begin{tabular}{ccccccc}
\toprule
$\varepsilon$ & $dt$ & $N_{\omega}$ & $\psi(x)=\tanh(x)$ & $\psi(x)=\frac{1}{1+x^2}$ & $\psi(x)=e^{-x^2/2}$ \\
\midrule
0.100 & $1.00\times10^{-4}$ & 20000 & 4.400e-02 & 3.107e-03 & 4.017e-03 \\
0.050 & $1.00\times10^{-4}$ & 20000 & 2.452e-02 & 1.493e-03 & 2.184e-03 \\
0.020 & $4.00\times10^{-5}$ & 20000 & 4.577e-03 & 2.660e-04 & 8.660e-04 \\
0.010 & $1.00\times10^{-5}$ & 20000 & 1.937e-03 & 8.900e-05 & 6.380e-04 \\
\bottomrule
\end{tabular}
\caption{\rm{Estimation
errors $|\mathbb{E}\psi(x_T^\varepsilon) - \mathbb{E}\psi(\bar{x}_T)|$ for selected test functions $\psi$.}}
\label{tab:weak_conv}
\end{table}

\section{Concluding Remarks}\label{sec:rem}
This work establishes the Smoluchowski-Kramers approximation for second-order stochastic differential equations (SDEs) with state-dependent friction, where the environment is modeled by a fast-varying SDE.
Future research can be directed to
explore multiscale frameworks that involve additional rapidly oscillating coefficients and the resulting homogenization effects \cite{RX21, RX21a}. Key open questions include the small-mass-limit behavior under simultaneous environmental fluctuations and homogenization, as well as the establishment of the central limit theorem,
and
large- and moderate-deviation principles.

\end{document}